\documentclass[11pt,a4paper]{article}
\usepackage{latexsym,amssymb,amsfonts,amsmath,amsthm,nccmath,float,enumitem,setspace,bm,authblk,appendix,graphicx}
\usepackage[usenames,dvipsnames]{xcolor}
\usepackage[hidelinks]{hyperref}
\usepackage[margin=2cm]{geometry}

\setlist{topsep=3pt,partopsep=0pt,itemsep=1pt,parsep=0pt}

\hypersetup{
    colorlinks,
    linkcolor={red!80!black},
    citecolor={blue!80!black},
    urlcolor={blue!80!black}
}

\newtheorem{theorem}{Theorem}[section]
\newtheorem{corollary}[theorem]{Corollary}
\newtheorem{conjecture}[theorem]{Conjecture}

\newtheorem{lemma}[theorem]{Lemma}
\newtheorem{proposition}[theorem]{Proposition}

\newtheorem{definition}[theorem]{Definition}
\newtheorem{claim}[theorem]{Claim}

\newtheorem{question}[theorem]{Question}

\DeclareMathOperator{\supp}{supp}

\newcommand{\eps}{\varepsilon}
\newcommand{\dcup}{\mathbin{\dot\cup}}
\newcommand{\ind}{\mathbf 1}
\newcommand{\cD}{\mathcal D}

\newcommand{\R}{\mathbb R}

\renewcommand{\thefootnote}{\alph{footnote}}

\def \leq {\leqslant}
\def \geq {\geqslant}

\let\oldproofname=\proofname
\renewcommand{\proofname}{\rm\bf{\oldproofname}}

\numberwithin{equation}{section}

\allowdisplaybreaks[4]

\begin{document}
\title{Exact minimum codegree thresholds for Steiner triple systems in 3-uniform hypergraphs}
\author[a]{Menglong Zhang}
\author[b]{Gennian Ge}
\affil[a]{Institute of Mathematics and Interdisciplinary Sciences, Xidian University, Xi'an, 710126, P.R. China}
\affil[b]{School of Mathematical Sciences, Capital Normal University, Beijing 100048, P.R. China}
\affil[ ]{mlzhang@bjtu.edu.cn; gnge@zju.edu.cn}

\date{}
\maketitle
\renewcommand{\thefootnote}{}
\footnotetext{Menglong Zhang is supported by the National Natural Science Foundation of China under Grant 12601639. Gennian Ge is supported by the National Key Research and Development Program of China under Grant 2025YFC3409900, the National Natural Science Foundation of China under Grant 12231014, and Beijing Scholars Program.}

\begin{abstract}
A Steiner triple system (STS($n$)) is a collection of $3$-element subsets of $n$ vertices such that every pair of vertices is contained in exactly one subset. This paper proves that for all sufficiently large \(n\equiv1,3\pmod6\), if $H$ is a $3$-uniform hypergraph on $n$ vertices with minimum codegree $\delta_2(H)\geq \frac{3n}{4}-2$, then $H$ contains an STS($n$). This resolves a conjecture posed by Lee [SIAM J. Discrete Math., 39 (2025) 657--680].  Moreover, this paper refines the construction of Lee and shows that the bound $\frac{3n}{4}-2$ is sharp.
\end{abstract}

\section{Introduction}
For $k \ge 2$, a $k$-uniform hypergraph $H=(V,E)$ consists of a vertex set $V$ and a hyperedge set $E\subseteq \binom{V}{k}$.
A $2$-uniform hypergraph is the usual graph. A \textit{matching} in a (hyper)graph $H$ is a collection of vertex-disjoint edges of $H$. A \textit{perfect matching} $M$ in a (hyper)graph $H$ is a matching that covers all vertices of $H$. For a $3$-uniform hypergraph $H$ and distinct vertices \(x,y\), write $N_H(xy)=\{z:xyz\in E(H)\}$ and $d_H(xy)=|N_H(xy)|$. Let $\delta_2(H)=\min\{d_H(xy):xy\in \binom{V(H)}{2}\}$ be the {\em minimum codegree} of $H$ and $\Delta_2(H)=\max\{d_H(xy):xy\in \binom{V(H)}{2}\}$ be the {\em maximum codegree} of $H$.

Dirac's theorem, a classical result in graph theory, states that every graph on \(n\) vertices with minimum degree at least \(n/2\) contains a Hamiltonian cycle. As a consequence, every graph with even order and minimum degree at least \(n/2\) contains a perfect matching. This theorem has been generalized to hypergraphs in several ways regarding the existence of perfect matchings in hypergraphs (cf. \cite{HLWY,HPS,LWY,TZ}). R\"odl, Ruci\'nski, and Szemer\'edi \cite{rrs} determined the codegree condition that guarantees a $3$-uniform hypergraph contains a perfect matching. They proved that for sufficiently large $n$ divisible by $3$, if $H$ is a $3$-uniform hypergraph on $n$ vertices with $\delta_2(H)\geq t(n)$, then $H$ contains a perfect matching, where
\[
 t(n)=
 \begin{cases}
 n/2-1,&n\equiv 0,6\pmod{12},\\
 (n-1)/2,&n\equiv 3\pmod{12},\\
 (n-3)/2,&n\equiv 9\pmod{12}.
 \end{cases}
\]

As perfect matchings in hypergraphs provide a partition of 0-dimensional objects (vertices), it is also very natural to consider a partition of higher-dimensional objects. A {\em Steiner triple system} (STS($n$)) is a collection of $3$-element subsets of $n$ vertices such that every pair of vertices is contained in exactly one subset. Kirkman \cite{Kirkman} in 1847 showed that an STS($n$) exists if and only if $n\equiv 1,3\pmod{6}$. Linial \cite{Linial} mentioned that a Steiner triple system can be considered as a two-dimensional generalization of a graph perfect matching, and initiated high-dimensional combinatorics that studies high-dimensional generalizations of many classical results. The following problem is a high-dimensional Dirac's problem.
\begin{question}
What is the minimum codegree condition on a 3-uniform hypergraph $H$ with $|V(H)|=n$ that guarantees $H$ contains a Steiner triple system {\rm (STS($n$))} as a subhypergraph?
\end{question}

Lee \cite{Lee} first considered the high-dimensional Dirac's problem, and showed that for any $\varepsilon>0$, there is $n_0=n_0(\varepsilon)$ that satisfies the following for all $n\ge n_0$ with $n\equiv 1$ or $3\pmod{6}$: if $H$ is a $3$-uniform hypergraph on $n$ vertices with $\delta_2(H)\geq\left(\frac{3+\sqrt{57}}{12}+\varepsilon\right)|V|$, then $H$ contains an STS($n$) as a subhypergraph. Zheng \cite{Zheng} improved the above result by changing $\frac{3+\sqrt{57}}{12}$ to $0.8579$. Very recently, Delcourt, Lesgourgues and Postle \cite{DLP26} further lowered the bound from $0.8579$ to $\frac 34$. Lee posed the following conjecture in \cite{Lee}.
\begin{conjecture}\label{conj:lee_conj_STS}
There exist \(n_0\) and $C$ such that, for every \(n\ge n_0\) with \(n\equiv1,3\pmod6\), every \(n\)-vertex \(3\)-uniform hypergraph \(H\) satisfying $\delta_2(H)\ge\frac{3n}{4}+C$ contains a spanning \(\operatorname{STS}(n)\).
\end{conjecture}

Our main theorem provides a solution of Conjecture \ref{conj:lee_conj_STS}.

\begin{theorem}\label{thm:main}
There exists \(n_0\) such that, for every \(n\ge n_0\) with
\(n\equiv1,3\pmod6\), every \(n\)-vertex \(3\)-uniform hypergraph
\(H\) satisfying
\[
 \delta_2(H)\ge\frac{3n}{4}-2
\]
contains a spanning \(\operatorname{STS}(n)\).
\end{theorem}
The following proposition implies that the bound $\frac{3n}{4}-2$ is the best possible.
\begin{proposition}\label{prop:construct-2}
For every sufficiently large $n$ with $n\equiv 1\text{ or }3\pmod{6}$, there is an $n$-vertex $3$-uniform hypergraph $H$ that has minimum codegree at least $\tfrac34 n -3$ but contains no $STS(n)$.
\end{proposition}
\subsection{Overview of the proof Theorem \ref{thm:main}}
The iterative absorption method is a powerful approach to graph decomposition problems. The general strategy is to reserve an absorber and then successively cover all edges outside a nested sequence of smaller vertex sets, until the remaining uncovered graph lies on a set of bounded size. The absorber then completes the decomposition.

To prove Theorem \ref{thm:main}, we regard a Steiner triple system in \(H\) as a decomposition of the complete graph \(K_{V(H)}\) into triangles whose vertex sets are hyperedges of \(H\). Throughout this overview, we call such triangles ``allowed''. The main difficulty is that the hypothesis \(\delta_2(H)\ge 3n/4-2\) provides no positive linear margin above \(3n/4\). We will construct the final absorber under \(\delta_2(H)\ge 3n/4-2\) and give an approximate decomposition and the cover down lemma under \(\delta_2(H)\ge 0.7499n\).

We begin by choosing a ``vortex''
\[
V(H)=U_0\supset U_1\supset\cdots\supset U_r,
\]
where each set has size approximately \(\varepsilon\) times that of its predecessor and \(|U_r|\) is bounded independently of \(n\).
We also require \(|U_i|\equiv1\pmod6\) for \(i\ge1\), which facilitates the divisibility and parity conditions needed later.

The construction of the absorber is the main ingredient that uses the exact threshold. For a graph \(L\), we seek a graph \(A\), edge-disjoint from \(L\), such that both \(A\) and \(A\cup L\) admit decompositions into allowed triangles. We first construct such an absorber when \(L\) is a single triangle, while avoiding all edges inside a prescribed bounded set \(S\). The central step is to find a short odd path in the intersection of two link graphs. Together with a preliminary switching construction, Theorem \ref{thm:local} provides an absorber with at most \(54\) edges for any prescribed triple.
Next we extend this construction to arbitrary triangle-divisible graphs in two stages. First, for each triangle-divisible graph \(L\), there is a \(B_L\) for which both \(B_L\) and \(B_L\cup L\) have ordinary triangle decompositions. These decompositions need not use allowed triangles. We then use the single-triangle absorbers to convert them into decompositions consisting entirely of allowed triangles. Taking templates for all possible triangle-divisible graphs on the terminal set gives a universal absorber \(A\) (see Theorem \ref{thm:universal}). Crucially, the bound on \(e(A)\) depends only on the size of the terminal set, and not on the size of the prescribed bounded set whose internal edges must be avoided.

An additional adjustment is needed to make this absorber compatible with the vortex. The covering procedure requires \(A[U_1]=\varnothing\), but our absorber construction cannot directly protect the first inner layer, whose size grows linearly with \(n\). Instead, we first construct \(A\) avoiding the internal edges of a bounded intermediate layer \(U_j\). We then modify the earlier layers by deleting the vertices of \(\operatorname{supp}(A)\setminus U_j\), together with a few additional vertices to restore the required congruences. Lemma \ref{lem:adjust} shows that this produces a modified nested sequence 
\[
U_0'\supset U_1'\supset\cdots\supset U_r'
\]
with \(A[U_1']=\varnothing\), while preserving the terminal layers and the necessary neighbourhood bounds. The independence of the absorber size from the protected-set size allows the parameters for this adjustment to be chosen without circular dependence.

The covering procedure also requires approximate decompositions with small maximum leave degree. In Sections 5 and 6, we establish these using fractional Steiner triple systems. We first obtain a fractional decomposition in which every allowed triangle has weight of order \(1/N\). Sampling according to these weights produces an almost regular auxiliary hypergraph whose vertices are edges and whose hyperedges represent allowed triangles. The R\"odl nibble argument then gives a packing leaving few uncovered edges. Since a small total number of uncovered edges does not ensure small maximum degree, we subsequently repair vertices with large leave degree. This is done by replacing selected triangles using perfect matchings in suitable link graphs. A bound on the number of matching edges of each colour controls the additional leave degree created at other vertices. The resulting approximation lemma remains applicable after a sparse even-degree graph has been excluded.

The Cover down lemma (Lemma \ref{lem:cover}) turns this approximation into a single step of the iteration. Given a current leave \(K_V-F\) and a smaller set \(U\subset V\), we first reserve a sparse bipartite graph between \(V\setminus U\) and \(U\), correcting its degree parities. After approximately decomposing the remaining edges, we cover each uncovered edge inside \(V\setminus U\) using a suitable vertex of \(U\). The remaining cross edges at a vertex \(v\in V\setminus U\) are then covered by a perfect matching in the link graph \(H(v)\) on its uncovered neighbourhood. A random selection from several candidate matchings ensures that the matchings for different vertices are pairwise edge-disjoint. We also forbid matching edges inside a prescribed deeper set \(Z\subset U\). The final leave is therefore \(K_U-F'\), where \(F'\) has small maximum degree, has even degrees, and satisfies \(F'[Z]=\varnothing\).

Starting with \(F_0=A\), we apply this lemma successively along the modified vortex, protecting \(U_{i+2}'\) when covering down from \(U_i'\) to \(U_{i+1}'\). At each stage, the leave has the form \(K_{U_i'}-F_i\), is triangle-divisible, and satisfies
\[
\Delta(F_i)\le\mu|U_i'|,
\qquad
F_i[U_{i+1}']=\varnothing.
\]
These conditions permit the next application of the lemma. Eventually, all edges outside \(A\) and a triangle-divisible graph \(L\subseteq K_{U_r}\) have been covered. The universal absorber supplies an allowed triangle decomposition of \(A\cup L\), completing the Steiner triple system.

\section{Preliminaries}\label{sec:tools}

A random variable has a hypergeometric distribution with parameters \(M,s,r\) if it equals \(|S\cap[r]|\), where \(S\) is a uniformly
chosen \(s\)-element subset of \([M]\).
We will often use the following Chernoff-type bounds.
\begin{lemma}{\rm \cite[Corollary~2.3, Remark~2.5, and Theorems~2.8 and~2.10]{JLR}}\label{lem:concentration}
Let \(s\ge1\), and let \(X\) be either a sum of \(s\) independent Bernoulli random variables or a hypergeometric random variable with parameters \(M,s,r\), where \(1\le s\le M\) and \(0\le r\le M\). Put \(\mu=\mathbb EX\).
Then the following hold.
\begin{enumerate}
\item[(i)] For every \(t\ge0\),
\[
\Pr(|X-\mu|>t)\le2e^{-2t^2/s}.
\]
\item[(ii)] For every \(0\le a\le3/2\),
\[
\Pr(|X-\mu|>a\mu)\le2e^{-a^2\mu/3}.
\]
\end{enumerate}
\end{lemma}
\begin{lemma}\label{lem:sum_random}{\rm \cite[Lemma 8]{raman}}
Let $X_1, \dots, X_n$ be Bernoulli random variables such that for all $i \in [n]$, $\Pr(X_i = 1 \mid X_1, \dots, X_{i-1}) \leq p$. Let $B \sim \text{Bin}(n,p)$ and $X = \sum_{i=1}^n X_i$. Then $\Pr(X \geq a) \leq \Pr(B \geq a)$ for all $a \geq 0$.
\end{lemma}

All (hyper)graphs are simple and are identified with their (hyper)edge sets throughout the rest of this paper.
For a (hyper)graph $H$, let $V(H)$ be the vertex set of $H$ and $e(H)$ be the number of (hyper)edges of $H$.
The notation \(\dcup\) denotes edge-disjoint union, and \(K_U\) is the complete graph on \(U\). For a triple \(T\), write \(K_T=\binom T2\).
Let \(\supp(G)\) be the set of nonisolated vertices of \(G\). The set of neighbours of a vertex $v$ in $G$ is denoted by $N_G(v)$ and \(N_G[v]=N_G(v)\cup\{v\}\). The {\em degree} of a vertex $v$ in $G$ is $d_G(v)=|N_G(v)|$.
Let $\delta(G)=\min\{d_G(x):x\in V(G)\}$ be the {\em minimum degree} of $G$ and $\Delta(G)=\max\{d_G(x):x\in V(G)\}$ be the {\em maximum degree} of $G$. A set of vertices is {\em independent} if no two of its elements are adjacent.

For a graph $G$ and $X\subseteq V(G)$, let $G-X$ be a graph that is obtained from $G$ by deleting all the vertices in $X$ and their incident edges and $G-x=G-\{x\}$. A graph $G$ is called {\em connected} if it is non-empty and any two of its vertices are linked by a path in $G$. A maximal connected subgraph of $G$ is a {\em component} of $G$ and an isolated vertex forms a {\em trivial component}. A {\em walk} (of {\em length} $k$) in a graph $G$ is a non-empty alternating sequence $v_0 e_0 v_1 e_1 \dots e_{k-1} v_k$ of vertices and edges in $G$ such that $e_i =v_i ,v_{ i+1 }$ for all $i < k$. If $v_0 = v_k$ , the walk is {\em closed}. We call a closed walk in a graph an {\em Euler tour} if it traverses every edge of the graph exactly once.
\begin{lemma}{\rm\cite[Theorem~1.8.1]{Diestel}}\label{lem:euler_tour}
A connected graph has an Euler tour if and only if every vertex has even degree.
\end{lemma}

A graph $G$ is called {\em $k$-connected} if $|G| > k$ and $G-X$ is connected for every set $X\subseteq V(G)$ with $|X| < k$.
A vertex $v\in V(G)$ is a {\em cutvertex} if removing $v$ increases the number of components of $G$.
For \(A,B\subseteq V(G)\), we call $P =x_0 \dots x_k$ {\em an \(A\)--\(B\) path} if $V (P)\cap A = \{x_0 \}$ and $V (P)\cap B = \{x_k \}$;
a single vertex in \(A\cap B\) is allowed as a path of length zero. A set \(S\subseteq V(G)\) \emph{separates} \(A\) from \(B\) if \(G-S\) contains no \((A\setminus S)\)--\((B\setminus S)\) path. In particular, a separating set may contain vertices of \(A\cup B\). We use the following classical form of Menger's theorem.
\begin{lemma}{\rm\cite[Theorem~3.3.1]{Diestel}}\label{lem:menger_thm} 
Let \(G\) be a graph and let \(A,B\subseteq V(G)\). The maximum number of pairwise vertex-disjoint \(A\)--\(B\) paths equals the minimum cardinality of a vertex set separating \(A\) from \(B\).
\end{lemma}

\begin{lemma}\label{lem:odd2}
In a \(2\)-connected nonbipartite graph, any two distinct vertices are joined by a path of odd length.
\end{lemma}
\begin{proof}
Let \(G\) be a \(2\)-connected nonbipartite graph, and fix distinct vertices \(b,c\in V(G)\). Since \(G\) is nonbipartite, it contains an odd cycle \(C\). Put \(A=\{b,c\}\) and \(B=V(C)\). Since \(G\) is \(2\)-connected, for every \(S\subseteq V(G)\) with \(|S|\le1\), the graph \(G-S\) is connected and both \(A\setminus S\) and \(B\setminus S\) are nonempty. Hence no such \(S\) separates \(A\) from \(B\).
It follows from Lemma \ref{lem:menger_thm} that there are two vertex-disjoint paths \(P_b\) and \(P_c\), from \(b\) and \(c\), respectively, to distinct vertices \(x,y\in V(C)\), each meeting \(C\) only at its end.
The convention allowing paths of length zero covers the case where
\(b\) or \(c\) lies on \(C\).

The two \(x\)--\(y\) arcs \(Q_1,Q_2\) of \(C\) have lengths of opposite parity, since their lengths sum to \(e(C)\), which is odd.
Concatenating \(P_b\), either \(Q_i\), and \(P_c\) traversed in reverse gives a \(b\)--\(c\) path of length
\[
 e(P_b)+e(Q_i)+e(P_c).
\]
These two lengths have opposite parity, so one of the resulting paths has odd length.
\end{proof}

For a hypergraph $H$, a {\em cover} of $H$ is a family of hyperedges whose union is the entire vertex set. The following theorem is due to Pippenger, following Frankl and R\"{o}dl (see \cite[Theorem~4.7.1]{AS15}).

\begin{theorem}\label{thm:Pippenger_cover}
For every integer $r \ge 2$ and reals $k \ge 1$ and $a > 0$, there are $\gamma = \gamma(r,k,a) > 0$ and $d_0 = d_0(r,k,a)$ such that for every $n$ and $D \ge d_0$ the following holds:

Every $r$-uniform hypergraph $H$ on a set $V$ of $n$ vertices in which all vertices have positive degrees and which satisfies the following conditions:
\begin{enumerate}
    \item For all vertices $x \in V$ but at most $\gamma n$ of them, $d(x) = (1 \pm \gamma)D$;
    \item For all $x \in V$, $d(x) < kD$;
    \item For any two distinct $x,y \in V$, $d(x,y) < \gamma D$;
\end{enumerate}
contains a cover of at most $(1 + a)(n/r)$ edges.
\end{theorem}

\begin{lemma}\label{lem:cover->matching}
Let $H$ be an $r$-uniform hypergraph on $V$ with $|V|=n$. If $F\subseteq H$ is a cover of at most $(1 + a)(n/r)$ hyperedges, then there is a matching $M\subseteq H$ with at least $(1-(r-1)a)(n/r)$ hyperedges.
\end{lemma}
\begin{proof}
Let \( F\subseteq H\) be a cover with $|F|\le(1+a)n/r$. Choose an inclusion-wise maximal matching \( M\subseteq F\), and write \(U=\bigcup_{e\in M}e\). By the definition of \( M \), every hyperedge of \(F\setminus M\) meets \(U\), and so every hyperedge of \(F\setminus M\) contains at most $r-1$ vertices outside \(U\). As \(F\) covers all vertices,
$n-r|M|=|V\setminus U|\le(r-1)\bigl(|F|-|M|\bigr).$
Thus \(|M|\ge n-(r-1)|F|\geq(1-(r-1)a)(n/r)\).
\end{proof}

\section{Vortices}\label{sec:completion}
\begin{definition}\label{def:vortex}
Let $H$ be a $3$-uniform hypergraph on $n$ vertices. A $(\delta,\eps, M)$-vortex in $H$ is a sequence $V(H)=U_0\supset U_1\supset\cdots\supset U_r$ with $r\ge1$ such that \begin{itemize}
    \item[(1)] $|U_i|\equiv1\pmod6$ for every $1\le i\le r$;
    \item[(2)] $\frac{2\eps}{3}|U_i|\le |U_{i+1}|\le\frac{3\eps}{4}|U_i|$ for every $0\le i<r$;
    \item[(3)] $M\le |U_r|<\frac{4(M+6)}{3\eps}$; and
    \item[(4)] $|N_H(ab)\cap U_{i+1}|\ge\delta |U_{i+1}|$ for any $ab\in\tbinom{U_i}{2}$ and any $0\le i<r.$
\end{itemize}
\end{definition}
The following lemma shows that every $3$-uniform hypergraph with minimum codegree at least \(3n/4-2\) contains a vortex needed for the iterative application of the cover down lemma (Lemma \ref{lem:cover}).

\begin{lemma}\label{lem:nested}
For every sufficiently large fixed \(M\), and for all sufficiently large \(n\), if $H$ is a \(3\)-uniform hypergraph on $n$ vertices with
\(\delta_2(H)\ge3n/4-2\), then $H$ has a $(\gamma_0,\eps, M)$-vortex, where $\gamma_0=0.74995$ and $\eps=10^{-5}$.
\end{lemma}
\begin{proof}
Put \(\xi=3/4-\gamma_0>0\) and \(\beta=3\varepsilon/4\). Let \(M\ge54\) be sufficiently large that
\[
\frac{2}{M}+\frac{M^{-1/3}}{1-\beta^{1/3}}\le\xi \text{ and } \left(\frac{3}{2\varepsilon}\right)^2
M^2e^{-2M^{1/3}}<1.
\]
Fix \(n\) sufficiently large in terms of \(M\).

Define \(m_0=n\) and \(m_{i+1}=\max\{m\leq\beta m_i:m\equiv1\pmod6\}\). Let $r=\max\{i\geq0:m_i\geq M\}$. For sufficiently large \(n\), we have \(r\ge1\). By the definition of $m_i$, $\beta m_i-6<m_{i+1}\le\beta m_i$.
For $0\leq i\leq r-1$, since \(\beta m_i\ge M\ge54\), $6\le\beta m_i/9=\varepsilon m_i/12$,
and so
\[
\frac{2\varepsilon}{3}m_i\le m_{i+1}\le\frac{3\varepsilon}{4}m_i.
\]
By the definition of $r$, $\beta m_r-6\leq m_{r+1}<M$. Then
\[
M\le m_r<\frac{M+6}{\beta}.
\]

Define
\[
\eta_0=\frac2n\ \text{ and }\ \eta_i=\frac2n+\sum_{j=1}^{i}m_j^{-1/3} \ \text{ for any }\ 1\le i\le r.
\]
For \(1\le j\le i\), \(m_{k+1}\le\beta m_k\) implies $m_j^{-1/3}\le\beta^{(i-j)/3}m_i^{-1/3}.$ Thus, for every \(0\le i\le r\),
\[
\eta_i
\le\frac2n+
m_i^{-1/3}\sum_{k=0}^{i-1}\beta^{k/3}
\le\frac2M+\frac{M^{-1/3}}{1-\beta^{1/3}}
\le\xi.
\]

We now construct the sets successively such that
\[
|U_i|=m_i,\ \text{ and }\ \delta_2(H[U_i])\ge \left(\frac34-\eta_i\right)m_i.
\]
Take \(U_0=V(H)\). The initial condition follows from $\delta_2(H)\ge\frac34n-2=\left(\frac34-\eta_0\right)n$.
Suppose that \(U_i\) has been chosen, where \(i<r\), and choose \(U_{i+1}\) uniformly at random from the \(m_{i+1}\)-element subsets of \(U_i\). For each fixed \(ab\in\binom{U_i}{2}\), let the random variable $X_{ab}=|N_H(ab)\cap U_{i+1}|$.
Note that
\[
\mathbb EX_{ab}
=\frac{m_{i+1}}{m_i}|N_H(ab)\cap U_i|
\ge\left(\frac34-\eta_i\right)m_{i+1}.
\]
Since $(\eta_{i+1}-\eta_i)m_{i+1}=m_{i+1}^{2/3}$, it follows from Lemma \ref{lem:concentration} (i) that
\[
\begin{aligned}
\Pr\!\left(
X_{ab}<\left(\frac34-\eta_{i+1}\right)m_{i+1}
\right)
\le
\Pr\!\left(
X_{ab}<\mathbb EX_{ab}-m_{i+1}^{2/3}
\right)
\le2e^{-2m_{i+1}^{1/3}}.
\end{aligned}
\]
Taking a union bound over all pairs in \(U_i\), the probability that any pair violates the desired inequality is at most
\[
2\binom{m_i}{2}e^{-2m_{i+1}^{1/3}}
\le
\left(\frac{3}{2\varepsilon}\right)^2
m_{i+1}^2e^{-2m_{i+1}^{1/3}}
<1,
\]
by \(m_{i+1}\ge(2\varepsilon/3)m_i\) and \(m_{i+1}\ge M\). Hence there exists a choice of \(U_{i+1}\subset U_i\) such that
\[
|N_H(ab)\cap U_{i+1}|
\ge\left(\frac34-\eta_{i+1}\right)m_{i+1}
\ \text{ for every }\ ab\in\binom{U_i}{2}.
\]
Since $ab\in\binom{U_i}{2}$ for any $ab\in\binom{U_{i+1}}{2}$, $\delta_2(H[U_{i+1}])\ge \left(\frac34-\eta_{i+1}\right)m_{i+1},$
completing the induction.

Finally, since \(\eta_{i+1}\le\xi\), $|N_H(ab)\cap U_{i+1}|\ge\left(\frac34-\xi\right)m_{i+1}=\gamma_0m_{i+1}$ for every \(0\le i<r\) and every \(ab\in\binom{U_i}{2}\). This completes the proof.
\end{proof}

Lemma \ref{lem:adjust} allows us to modify the vortex in Lemma \ref{lem:nested} so that the first inner set contains no edge of a prescribed graph with a bounded number of edges, while keeping the terminal layers unchanged.

\begin{lemma}\label{lem:adjust}
Let $\gamma_0=0.74995$, $\eps=10^{-5}$, \(\beta=3\varepsilon/4\), $\zeta=0.00005$ and $\gamma=0.7499$.
Suppose that a $3$-uniform hypergraph $H$ has a $(\gamma_0,\eps, M)$-vortex $V(H)=U_0\supset U_1\supset\cdots\supset U_r$, where $m_i=|U_i|$ for every $0\leq i\leq r$. Let \(C\ge1\), set \(R_0=2C+5\), and choose a fixed integer \(t\) with
\begin{equation}\label{eq:t-choice}
 t>\left\lceil\frac{M+6}{\beta}\right\rceil+R_0,\ \  t\ge4R_0\ \text{ and }\ \zeta t\ge R_0.
\end{equation}
Assume \(n>t\), and let \(j\) be the first index with \(m_j\le t\).
If a graph \(A\) satisfies \(e(A)\le C\) and \(A[U_j]=\varnothing\), then there is another sequence $V(H)=U_0'\supset U_1'\supset\cdots\supset U_r'$
such that 
\begin{gather}
 U_i'=U_i\ (i\ge j),\qquad A[U_1']=\varnothing,\label{eq:adjust-avoid}\\
 |U_i'|\equiv1\pmod6\ (i\ge1),\qquad |U_i'|\ge M\ (i\ge1),\\
 \eps|U_i'|/2\le|U_{i+1}'|\le\eps|U_i'|,\\
 |N_H(ab)\cap U_{i+1}'|\ge\gamma|U_{i+1}'|\quad(ab\in\tbinom{U_i'}2).\label{eq:adjust-neighbours}
\end{gather}
In particular \(\delta_2(H[U_i'])\ge\gamma|U_i'|\) for \(i\ge1\).
\end{lemma}
\begin{proof}
The index \(j\) exists since \(m_r<(M+6)/\beta<t<n\). Let \(X=\supp(A)\setminus U_j\). Note that \(|X|\le2C\) by \(e(A)\le C\), and for $1\le i\le j-1$, $|U_i\setminus(X\cup U_{i+1})|\ge(1-3\eps/4)m_i-2C>5$ by \(m_i>t\) and \eqref{eq:t-choice}.
Keep all layers of index at least \(j\) unchanged. For \(i=j-1,j-2,\ldots,1\), delete \(X\cap U_i\) and then at most five more vertices outside the already chosen \(U_{i+1}'\), to obtain \(|U_i'|\equiv1\pmod6\). Let \(U_0'=U_0\).

By the above construction, $U_i'=U_i$ for $i\ge j$ and $U'_i\cap X=\emptyset$ for \(1\leq i\leq j-1\). Since $U'_1\cap X=\emptyset$ and $A[U_j]=\varnothing$, \(A[U_1']=\varnothing\).
Write \(r_i=m_i-|U_i'|\). Every changed layer has \(m_i>t\) and \(0\le r_i\le R_0\); unchanged layers have \(r_i=0\). Then the changed layers have size at least \(m_i-R_0>t-R_0>M\), and the other layers already have size at least \(M\). For $1\le i\le j-1$, since $m_i>t\geq4R_0\geq4r_i$, \(3m_i/4\le|U_i'|\le m_i\); for $i=0,j,\dots,r$, $|U_i'|=m_i$. To sum up, \(3m_i/4\le|U_i'|\le m_i\) for $0\leq i\leq r$. Then for $0\leq i<r$,
$$|U'_{i+1}|\le m_{i+1}\leq\frac{3\eps m_i}{4}\leq\eps|U'_i|\ \text{ and }\ |U'_{i+1}|\ge \frac{3m_{i+1}}{4}\geq\frac{\eps m_i}{2}\geq\frac{\eps|U'_i|}{2}.$$

For any \(ab\in\binom{U_i'}2\), by Definition \ref{def:vortex} (4), $ |N_H(ab)\cap U_{i+1}'|\ge\gamma_0m_{i+1}-r_{i+1}.$
For $i\geq j-1$, since $r_{i+1}=0$, (\ref{eq:adjust-neighbours}) holds.
For $i<j-1$,
\[
 \gamma_0m_{i+1}-r_{i+1}-\gamma(m_{i+1}-r_{i+1})=\zeta m_{i+1}-(1-\gamma)r_{i+1}\ge\zeta t-R_0\ge0.
\]
Then (\ref{eq:adjust-neighbours}) holds. The minimum-codegree assertion follows by applying this neighbour bound at the preceding layer to pairs in \(U_i'\).
\end{proof}

\section{Absorbers}\label{sec:local}
This section constructs \(K_3\)-absorbers that avoid a prescribed protected set while having bounded size. The argument proceeds in two stages. We first establish a short odd-path result for certain dense auxiliary graphs. We then use these paths to construct absorbers for individual triples and combine them into universal absorbers for arbitrary triangle-divisible graphs.

\subsection{Odd paths in dense graphs}

To prove Lemma \ref{lem:structure}, we will often use a simple fact: If an \(r\)-vertex graph \(J\) satisfies \(\delta(J)>(r+1)/2\) and $r\geq4$, then any two distinct vertices are joined by paths of lengths two and three. Indeed, the existence of paths of length two follows from the common-neighbour bound. Given distinct \(x,y\), choose \(z\in N_J(x)\setminus\{y\}\) and then \(w\in N_J(z)\cap N_J(y)\setminus\{x\}\). Such a \(w\) exists because \(|N_J(z)\cap N_J(y)|\ge2\delta(J)-r>1\).

\begin{lemma}\label{lem:structure}
Let \(q\ge20\) be an integer, and let \(G\) have \(2q+1\) vertices. Suppose that \(S\) is an independent set with \(s=|S|\le q/4\), and $d_G(v)\ge q-1$ for each $v\notin S$ and $d_G(v)\ge q-s$ for each $v\in S$.
If distinct vertices \(b,c\) are not joined by an odd path, then either \(G\) has two components of orders \(q,q+1\), or \(G\) is connected
and bipartite, with part sizes \(q-1,q+2\) or \(q,q+1\).
\end{lemma}
\begin{proof}
Note that no vertex is isolated by $d_G(v)\ge \min\{q-1,q-s\}>0$. Since \(S\) is independent, every component contains a vertex outside \(S\). As $d_G(v)\ge q-1$ for any \(v\notin S\), each component has at least \(q\) vertices, and so the desired conclusion is obtained when \(G\) is disconnected. Suppose that \(G\) is connected in the following.

Assume that \(G\) has a cutvertex \(v\). For each component $C$ of \(G-v\), if $C$ does not contain any vertex outside $S$, then $C=\{x\}\subseteq S$ since \(S\) is independent, and so $d_G(x)\leq 1$. This is a contradiction with $d_G(x)\ge q-s>1$. Thus every component of \(G-v\) contains a vertex outside \(S\). Then each component of \(G-v\) has at least \(q-1\) vertices.
Since $|V(G-v)|=2q$, there are exactly two components of \(G-v\), say \(C_1,C_2\), and \(q-1\le|V(C_i)|\le q+1\). For every $x\in C_i$, $d_{C_i}(x)\geq d_G(x)-1$. Since \(\delta(G)\ge3q/4\) and $q\geq 20$,
\[
 \delta(C_i)\ge3q/4-1>(|V(C_i)|+1)/2.
\]

Let $A_i=N_G(v)\cap V(C_i)$. Note that $A_i\not=\emptyset$ since \(v\) is a cutvertex. Claim that for each \(x\in C_i\), there is an odd \(v\)--\(x\) path, and if $A_i\not=\{x\}$, then there is an even \(v\)--\(x\) path. Indeed, if $vx\in G$, then $vx$ is an odd \(v\)--\(x\) path. For $vx\not\in G$, take $a\in A_i$. By the preceding fact, $C_i$ has an \(a\)--\(x\) path of length $2$, and so there is a \(v\)--\(x\) path of length $3$.
Suppose that $A_i\not=\{x\}$. Let $a\in A_i\setminus\{x\}$. By the preceding observation, $C_i$ has an \(a\)--\(x\) path of length $3$, and so there is a \(v\)--\(x\) path of length $4$.

If $v\in\{b,c\}$, then there is an odd \(b\)--\(c\) path by the above claim, a contradiction. If $v\not\in\{b,c\}$ and $b,c\in C_i$ for some $i$, then $C_i$ has a \(b\)--\(c\) path of length $3$ by the preceding fact, a contradiction. Suppose that $v\not\in\{b,c\}$, $b\in C_i$ and $c\in C_{3-i}$. If $A_i\not=\{b\}$ (resp. $A_{3-i}\not=\{c\}$), then there are an even (resp. odd) $b$--$v$ path and an odd (resp. even) $c$--$v$ path, and so $G$ has an odd $b$--$c$ path, a contradiction. If $A_i=\{b\}$ and $A_{3-i}=\{c\}$, then $d_G(v)=2$, a contradiction. Thus \(G\) does not have a cutvertex. That is, $G$ is $2$-connected. It follows from Lemma \ref{lem:odd2} that $G$ is a bipartite graph.

Each part contains a vertex outside \(S\), since otherwise a vertex in the other part would have degree at most \(s<q-1\), a contradiction. Since $d_G(v)\ge q-1$ for any \(v\notin S\), both parts have size at least \(q-1\). This completes the proof.
\end{proof}

\begin{lemma}\label{lem:short}
Let \(q\ge20\), and let \(G\) have \(2q+1\) vertices. Suppose that \(S\) is an independent set with \(s=|S|\le q/4\), and $d_G(v)\ge q-1$ for each $v\notin S$ and $d_G(v)\ge q-s$ for each $v\in S$.
If two vertices are joined by an odd path, then they are joined by one of length at most \(15\).
\end{lemma}
\begin{proof}
Let \(P=v_0\cdots v_\ell\) be a shortest odd path between the given vertices. If $v_iv_j\in G$ such that $j-i\geq2$ and $j-i$ is odd, then $v_0\cdots v_iv_j\cdots v_\ell$ is a shorter odd path, a contradiction. Thus every chord \(v_iv_j\) has \(j-i\) even.
For any two chords \(v_iv_j\) and \(v_hv_t\) with $i<j$ and $h<t$, if $j\leq h$, then $v_0\cdots v_iv_j\cdots v_hv_t\cdots v_\ell$ is a shorter odd path, a contradiction. Hence $j>h$ for any \(v_iv_j\) and \(v_hv_t\) with $i<j$ and $h<t$. Suppose that there are chords of $P$. Let $a=\max\{i:v_iv_j\ \text{is a chord and } i<j\}$ and $d=\min\{j:v_iv_j\ \text{is a chord and } i<j\}$. Therefore $$a<d.$$
Split the path $P$ into the two consecutive sets $\{v_0,\dots,v_a\}$ and $\{v_{a+1},\dots,v_{l}\}$. Note that every chord of $P$ joins these two sets. If there are no chords, then choose any cut.

Suppose \(\ell\ge17\). The larger side of the cut contains at least nine consecutive path vertices, among which we can select \(v_i,v_{i+4},v_{i+8}\). Let \(h\) be the number of vertices on the smaller side, so \(h\le(\ell+1)/2\). For $u,w\in\{v_i,v_{i+4},v_{i+8}\}$ with $u\not=w$, if $(N_G(u)\cap N_G(w))\setminus V(P)\not=\emptyset$, then $v_0\cdots u f w\cdots v_\ell$ is a shorter odd path for some $f\in (N_G(u)\cap N_G(w))\setminus V(P)$, a contradiction. Hence their neighbours outside \(P\) are pairwise disjoint for any two vertices in $\{v_i,v_{i+4},v_{i+8}\}$. Then $$\sum_{u\in\{v_i,v_{i+4},v_{i+8}\}}|N_G(u)\setminus V(P)|\leq |V(G)|-|V(P)|=2q-\ell.$$
Since $i\leq a<a+1\leq j$ for any chord $v_iv_j$, each selected vertex has at most \(2+\lceil h/2\rceil\) neighbours on \(P\). By \(\delta(G)\ge3q/4\),
\[
 \frac{9q}{4}\le\sum_{u\in\{v_i,v_{i+4},v_{i+8}\}}|N_G(u)|
 \le3\left(2+\left\lceil\frac h2\right\rceil\right)+2q-\ell\le\frac{3(h+5)}{2}+2q-\ell
 \le2q+\frac{33-\ell}{4}.
\]
Thus \(q+\ell\le33\), contrary to \(q\ge20\) and \(\ell\ge17\).
As \(\ell\) is odd, it follows that \(\ell\le15\).
\end{proof}

\subsection{A $K_3$-absorber for a prescribed triple}

A graph is {\em $K_3$-divisible} if every degree is even and its number of edges is divisible by three. A {\em $K_3$-decomposition} of $G$ is a collection $\mathcal F$ of copies of $K_3$ in $G$ such that every edge of $G$ is contained in exactly one of these copies. For graphs $L$ and $A$, we say that $A$ is a {\em $K_3$-absorber} for $L$ if $A$ and $L$ are edge-disjoint and both $A$ and $A\dcup L$ admit a $K_3$-decomposition.

The {\em shadow} of a $3$-uniform hypergraph \(J\) is the graph \(\partial J=\{xy:d_J(xy)>0\}\), and the {\em link graph} of $J$ is \(J(v)=\{xy:vxy\in E(J)\}\). 
A hypergraph is {\em linear} if distinct hyperedges meet in at most one vertex. A $3$-uniform hypergraph $H$ {\em has a \(K_3\)-decomposition of a graph $G$} if there is a subhypergraph $H'\subseteq H$ such that $\partial H'=G$ and $H'$ is linear.
We say a $3$-uniform hypergraph $H$ {\em has a $K_3$-absorber for a graph $L$} if there is a graph $A$ such that $A$ and $L$ are edge-disjoint, and $H$ has a $K_3$-decomposition of  both $A$ and $A\dcup L$.

\begin{lemma}\label{lem:pivot}
Let $k$ be an integer and \(H\) be a $3$-uniform hypergraph on \(n=4k+1\) vertices with \(\delta_2(H)\ge3k-1\). Let \(S\subseteq V(H)\) with \(s=|S|\), and assume
\begin{equation}\label{eq:k-large}
 k\ge100(s+4)^2.
\end{equation}
For every triple \(T\not\subseteq S\), \(H\) has a $K_3$-absorber \(A_T\) for \(K_T\) such that
\[
 A_T\cap K_S=\varnothing,\ \text{ }\ e(A_T)\le45\ \text{ and  } \ |\supp(A_T)\setminus T|\le15.
\]
\end{lemma}
\begin{proof}
For \(T\in H\), let $A_T$ be the empty graph. Suppose that $T\not\in H$ in the following. Write \(T=abc\), where
\(a\notin S\), and put
\[
 D=N_H(bc)\setminus S,\quad m=|D|,\quad
 W=V(H)\setminus\{a\},\ \text{ and }\ R=W\setminus D.
\]
Then \(D\cap(S\cup\{a,b,c\})=\varnothing\),
\begin{equation}\label{eq:DR-size}
 m\ge3k-1-s\ \text{ and }\ |R|\le k+s+1.
\end{equation}
Let $F=\{xy:axy\not\in H\}$ be a graph on \(W\), and write \(M(uv)=\{z\in V(H)\setminus\{u,v\}:zuv\not\in H\}\). By \(\delta_2(H)\ge3k-1\), \(\Delta(F)\le k\) and \(|M(uv)|\le k\).
For each \(d\in D\), consider the graph
\[
 G_d=(H(a)\cap H(d))-K_S
\]
on \(V(H)\setminus\{a,d\}\), where $H(a)=\{xy:axy\in H\}$ is a link graph.

For $v\in V(H)\setminus\{a,d\}$, let $B_1(v)=\{x\in V(H)\setminus\{a,d,v\}:avx\not\in H\}$ and $B_2(v)=\{x\in V(H)\setminus\{a,d,v\}:dvx\not\in H\}$.
Note that $|B_1(v)|=d_F(v)-\ind_{dv\in F}$ and $|B_2(v)|=|M(dv)|-\ind_{adv\not\in H}=|M(dv)|-\ind_{dv\in F}$. Since $d\not\in M(dv)$ and $a\not\in N_F(v)$, $B_1(v)\cap B_2(v)=N_F(v)\cap M(dv)$. By the principle of inclusion-exclusion,
\begin{align*}
d_{H(a)\cap H(d)}(v)&=|V(H)\setminus\{a,d,v\}|-|B_1(v)|-|B_2(v)|+|B_1(v)\cap B_2(v)|\\
  &=4k-2-(d_F(v)-\ind_{dv\in F})-(|M(dv)|-\ind_{dv\in F})+|N_F(v)\cap M(dv)|\\
  &\ge2k-2+2\ind_{dv\in F}+(k-d_F(v))+|N_F(v)\cap M(dv)|.
\end{align*}
Then for \(v\notin S\cup\{a,d\}\),
\begin{equation}\label{eq:common-degree}
 d_{G_d}(v)\ge2k-2+2\ind_{dv\in F}+(k-d_F(v))+|N_F(v)\cap M(dv)|.
\end{equation}
Since $\ind_{dv\in F}\geq0$, $k\geq d_F(v)$ and $|N_F(v)\cap M(dv)|\geq0$, $d_{G_d}(v)\ge2k-2$ for \(v\notin S\cup\{a,d\}\).
For \(v\in S\), deleting \(K_S\) loses at most \(s-1\) further edges, and so $d_{G_d}(v)\geq 2k-s-1$. To sum up, for any $d\in D$,
$$|V(G_d)|=2q+1, \ \ s\leq \frac q4,\ \ d_{G_d}(v)\ge q-1\ (v\not\in S),\ \text{ and }\ d_{G_d}(v)\ge q-s\ (v\in S),$$
where \(q=2k-1\).

\begin{claim}\label{clm:Gd_oddpath}
There is some $d\in D$ such that \(G_d\) contains an odd \(b\)--\(c\) path.
\end{claim}
\begin{proof}
Assume that \(G_d\) has no odd \(b\)--\(c\) path for every $d\in D$. By Lemma~\ref{lem:structure}, for every $d\in D$, \(G_d\) either has two components of orders \(2k-1,2k\), or is connected and bipartite, with part sizes \(2k-2,2k+1\) or \(2k-1,2k\).

\noindent{{\bf Case 1. \(G_d\) has two components of orders \(2k-1,2k\) for some $d$.}}
Note that \(\Delta(G_d)\leq2k-1\). Choose \(e\in D\setminus\{d\}\). By the structure of $G_e$, $\Delta(G_e)\leq2k+1$. It follows from \eqref{eq:common-degree} that \(2k+1\ge d_{G_e}(d)\ge 2k-2+ k-d_F(d)\). Then $d_F(d)\ge k-3> s$.
Thus there is $u\in N_{F}(d)\setminus S$, that is, $\ind_{du\in F}=1$. By \eqref{eq:common-degree}, $d_{G_d}(u)\ge2k.$ This is a contradiction with \(\Delta(G_d)\leq2k-1\).

\noindent{{\bf Case 2. \(G_d\) is a bipartite graph with part sizes \(2k-2,2k+1\) for some $d$.}}
Let $B$ be a part in \(G_d\) of size \(2k+1\). For each \(v\in B\setminus S\), it follows from \eqref{eq:common-degree} and \(d_{G_d}(v)\le2k-2\) that \(d_F(v)=k\), \(dv\notin F\), and \(d_{G_d}(v)=2k-2\). Then \(v\) is adjacent in \(G_d\) to every vertex of the opposite part. Thus for every $v\in B\setminus S$,
\begin{equation}\label{eq:unbalanced-regular}
 d_F(v)=k\ \text{ and }\ N_F(v)\subseteq B.
\end{equation}

Note that $V(G_d)=W\setminus\{d\}$ and $d\in D$. By \eqref{eq:DR-size}, $|D\cap B|=|D|-|D\setminus B|\geq|D|-|W\setminus B|\geq 3k-1-s-(2k-1)>0$. Choose a vertex \(e\in D\cap B\). Let \(B_e\) be the larger part of \(G_e\), with \(|B_e|=2k+\eta\) for \(\eta\in\{0,1\}\), and put \(X=B\cap B_e\), \(Y=B\setminus B_e\). Since $|B_e\cap B|\geq |B_e\setminus\{d\}|-(2k-2)>0$, \(X\ne\varnothing\).

Suppose, for a contradiction, that \(X\subseteq S\). Choose $z\in X$.
For $w\in B_e\setminus S$, we have $zw\in E(F)$ or $w\in M(ez)$, and so
\[
 |N_F(z)\cap(B_e\setminus S)|\ge|B_e\setminus S|-|M(ez)|\ge|B_e|-|S|-|M(ez)| \ge k-s.
\]
Note that $B$ does not contain any element of $B_e\setminus S$ by $X\subseteq S$. Hence $$|N_F(z)\setminus B|\geq|N_F(z)\cap(B_e\setminus S)|\ge k-s.$$
Recall that \(z\in B\cap S\). For each $w'\in B\setminus S$ with $zw'\not\in E(F)$, we have $azw'\in E(H)$ and $zw'\not\in G_d$, and so $dzw'\not\in E(H)$ by $w'\not\in S$. That is, \(w'\in M(dz)\). Since $|M(dz)|\leq k$, there are at most $k$ nonneighbours of $z$ in $F$ within $B\setminus S$, and so $|N_F(z)\cap(B\setminus S)|\geq|B\setminus S|-k\geq k+1-|B\cap S|$. By $d_F(z)=|N_F(z)|\leq k$ and $|N_F(z)\cap B|\geq|N_F(z)\cap(B\setminus S)|$,
$$|N_F(z)\setminus B|=|N_F(z)|-|N_F(z)\cap B|\le |B\cap S|-1\le s-1.$$
This is a contradiction. Thus \(X\setminus S\ne\varnothing\).

For any \(x\in X\setminus S\), by \eqref{eq:unbalanced-regular}, $|X|-1=|X\setminus\{x\}|\geq|N_F(x)\cap B_e|$. For each $w\in B_e\setminus \{x\}$ with $xw\not\in E(F)$, we have $axw\in E(H)$ and $xw\not\in G_e$, and so $exw\not\in E(H)$ by $x\not\in S$. Thus \(w\in M(ex)\). Since $|M(ex)|\leq k$, there are at most $k$ nonneighbours of $x$ in $F$ within $B_e\setminus \{x\}$, and so $|N_F(x)\cap B_e|=|N_F(x)\cap (B_e\setminus \{x\})|\geq |B_e\setminus \{x\}|-k\geq k+\eta-1$. Thus
$$|X|-1\geq|N_F(x)\cap B_e|\geq k+\eta-1.$$
That is, $|X|\geq k+\eta.$
On the other hand, let \(Y_0=N_F(e)\setminus S\), so \(|Y_0|\ge k-s\) by \eqref{eq:unbalanced-regular}. Every \(y\in Y_0\) has degree at least \(2k\) in \(G_e\) by $ey\in E(F)$ and \eqref{eq:common-degree}, and hence $y$ lies in the smaller part of $G_e$ (i.e., $y\not\in B_e$) and has at most \(\eta\) \(F\)-neighbours in \(B_e\).
By \eqref{eq:unbalanced-regular}, \(Y_0\subseteq Y=B\setminus B_e\), and so $N_F(y)\subseteq B$ for any $y\in Y_0$. Note that
$$k=d_F(y)=|N_F(y)\setminus B_e|+|N_F(y)\cap B_e|\le |Y\setminus\{y\}|+\eta=|Y|-1+\eta.$$
Then $|Y|\ge k+1-\eta$. Since $|X|+|Y|=|B|=2k+1$,
\[
 |X|=k+\eta\ \text{ and }\ |Y|=k+1-\eta.
\]
Recall that $d_F(v)=k$ and $ N_F(v)\subseteq B$ for each $v\in B\setminus S$. Equality implies that in the graph $F$, each \(x\in X\setminus S\) is adjacent to all of \(X\setminus\{x\}\) and exactly \(1-\eta\) vertices of \(Y\), while each \(y\in Y_0\) is adjacent to all of \(Y\setminus\{y\}\) and exactly \(\eta\) vertices of \(X\).

Let $e_F(X,Y)$ be the number of edges in $F$ between $X$ and $Y$.
For $\eta=0$, $|X|=k$, and so $|X\setminus S|\geq k-s$. Then $e_F(X,Y)\geq k-s$. For $\eta=1$, $e_F(X,Y)\geq k-s$ by \(|Y_0|\ge k-s\). To sum up, $$e_F(X,Y)\geq k-s.$$
If $\eta=0$, then $N_F(y)=Y\setminus\{y\}$ for each $y\in Y_0$. 
That is, every vertex in $Y\setminus Y_0$ has at least $k-s$ neighbors in $Y$. Since $d_F(w)\leq k$, $|N_F(w)\cap X|\leq s$ for each $w\in Y\setminus Y_0$. By $|Y|=k+1$ and $|Y_0|\geq k-s$, $|Y\setminus Y_0|\leq s+1$, and so $e_F(X,Y)\le s(s+1)$.
If $\eta=1$, then \(N_F(x)=X\setminus\{x\}\) for each \(x\in X\setminus S\). That is, every vertex in $X\setminus (X\setminus S)$ has at least $|X\setminus S|\geq k+1-s$ neighbors in $X$. Since $d_F(w)\leq k$, $|N_F(w)\cap Y|\leq s-1$ for each $w\in X\setminus (X\setminus S)$, and so $e_F(X,Y)\le s(s-1)\leq s(s+1)$.
Hence
\[
 e_F(X,Y)\le s(s+1),
\]
a contradiction. 

\noindent{{\bf Case 3. \(G_d\) is a bipartite graph with part sizes \(2k-1,2k\) for each $d$.}}
Write \(A_d,B_d\) for the smaller and larger parts of \(G_d\), and set \(P_d=A_d\cup\{d\}\). Note that $\Delta(G_d)\leq 2k$ for every $d\in D$. For any $v\in W\setminus S$, by \eqref{eq:common-degree} with $d\in D\setminus\{v\}$,
\begin{equation}\label{eq:F-degree}
 d_F(v)\ge k-2.
\end{equation}
If \(dv\in F\) with $d\in D$ and \(v\notin S\), then \(d_{G_d}(v)=2k\) and \(d_F(v)=k\) by \eqref{eq:common-degree}. Hence \(v\in A_d\) and \(v\) is adjacent in \(G_d\) to all of \(B_d\), and so $N_F[v]\subseteq P_d$. To sum up,
\begin{equation}\label{eq:full-small}
 dv\in F,\ d\in D,\ v\notin S\quad\Longrightarrow\quad d_F(v)=k,\quad N_F[v]\subseteq P_d.
\end{equation}
For distinct \(d,e\in D\), applying \eqref{eq:common-degree} at \(d\)
in \(G_e\) also gives
\begin{equation}\label{eq:missing-intersection}
 |N_F(d)\cap M(de)|\le2-2\ind_{de\in F}.
\end{equation}
Recall that for \(v\in V(G_d)\),
\begin{equation}\label{eq:common-minimum}
 d_{G_d}(v)\ge
 \begin{cases}2k-2,&v\notin S,\\2k-s-1,&v\in S.\end{cases}
\end{equation}

Claim that if \(de\in F[D]\), then
\begin{equation}\label{eq:outside-twins}
 N_F[d]\setminus S=N_F[e]\setminus S.
\end{equation}
Indeed, $d,e\in N_F[d]\setminus S$ and $d,e\in N_F[e]\setminus S$ by \(de\in F[D]\). Assume that there is \(z\in N_F[d]\setminus S\) such that \(z\not\in N_F[e]\setminus S\) and $z\not\in\{d,e\}$. Note that \(aez\in H\), and \(e,z\in A_d\) by \eqref{eq:full-small}. Since \(aez\in H\) but \(ez\notin G_d\), we have \(dez\notin H\) (i.e., $z\in M(de)$), contradicting \eqref{eq:missing-intersection}. Interchanging \(d,e\) proves the equality. Thus every component of \(F[D]\) is a clique, and every vertex of a nontrivial component has degree \(k\) in \(F\) by \eqref{eq:full-small}.

Assume that every component of \(F[D]\) has order \(r\le s+3\). Note that each vertex of a nontrivial component has at most \(s+2\) neighbours in \(D\), and so at least \(k-s-2\) neighbours in \(R\). The same lower
bound holds for trivial components by \eqref{eq:F-degree}. Thus
\[
 (3k-s-1)(k-s-2)\le|D|(k-s-2)\le e_F(D,R)\le k|R|\le k(k+s+1),
\]
contrary to \eqref{eq:k-large}. Thus there is some component \(U\) of \(F[D]\) that has order \(r\ge s+4\).

Let $Z=\{z\in S:z \text{ is adjacent to some but not all of }U\}$. If \(z\in Z\), then choose \(d,e\in U\) with \(zd\in F\) and \(ze\notin F\). Since \(de\in F\) and \(dz\in F\), \(dez\in H\) by \eqref{eq:missing-intersection}. By \(ze\notin F\) (i.e., \(aez\in H\)), \(ez\in G_d\). By \eqref{eq:full-small}, $e\in A_d$, and so \(z\in B_d\).
For every \(f\in U\setminus\{d\}\), however, \eqref{eq:full-small} gives \(N_F[f]\subseteq P_d\). Since $z\in B_d$, $z$ is not adjacent to $f$ in $F$. Then $N_F(z)\cap U=\{d\}$. 
Therefore $$e_F(U,Z)=|Z|\leq s<r.$$
All vertices of \(U\) have degree \(k\), and the same closed neighbour outside \(S\) by \eqref{eq:outside-twins} in $F$. Hence each has the same number of neighbors inside $S$. Vertices in $S$ adjacent to the whole set $U$ contribute equally for every $u\in U$, so each $u$ also has the same number of neighbors in $Z$, which we denote by $q$. Then $$e_F(U,Z)=qr.$$
To sum up, \(rq\le s<r\), and so \(q=0\). Therefore, every vertex in $S$ is either adjacent to all of $U$ or nonadjacent to all of $U$. It follows that there is some set \(C\) such that
\begin{equation}\label{eq:full-twins}
 N_F[u]=C\ \text{ for any } u\in U,\ \ |C|=k+1,\ \text{ and }\ C\cap D=U.
\end{equation}

We claim that, for every \(d\in D\), the set \(C\setminus\{d\}\) lies in a single part of \(G_d\). Indeed, for \(d\in U\), choose \(e\in U\setminus\{d\}\). Then \eqref{eq:full-small} implies \(C=N_F[e]\subseteq P_d\). Now suppose \(d\notin U\). By $C\cap D=U$, \(d\notin C\). If \(U\) meets both parts, then put \(p=|U\cap A_d|>0\) and \(q=|U\cap B_d|>0\).
Since \(F[U]\) is a clique, $d_{G_d}(u)\le2k-q$ for $u\in U\cap A_d$ and $d_{G_d}(u')\le2k-1-p$ for $u'\in U\cap B_d$. By \eqref{eq:common-minimum}, $d_{G_d}(u)\geq 2k-2$ for all $u\in U$, and so
\[
 (2k-2)+(2k-2)\le(2k-q)+(2k-1-p).
\]
Thus \(r=p+q\le3\), a contradiction with $r\geq s+4$. Hence \(U\) lies in one part. Recall that every \(z\in C\setminus U\) is adjacent to all of \(U\) in the graph \(F\).
If \(z\) lay in the opposite part, then \(d_{G_d}(z)\le2k-r\), contradicting \eqref{eq:common-minimum} and \(r\ge s+4\). This proves the claim.

Assume that there is \(xy\in K_C\setminus K_S\) such that \(xy\not\in F\). By \eqref{eq:full-twins}, $x\not\in U$ and $y\not\in U$, and so $x\not\in D$ and $y\not\in D$. Recall that for every \(d\in D\), the set \(C\setminus\{d\}\) lies in a single part of \(G_d\). Thus \(xy\notin G_d\) for every \(d\in D\). Since \(xy\not\in F\) (i.e., \(axy\in H\)) and \(xy\notin K_S\), we obtain \(dxy\notin H\). Thus \(D\subseteq M(xy)\), contrary to \(|D|>k\).
Thus
\begin{equation}\label{eq:closed-neighbourhood-edges}
 K_C\setminus K_S\subseteq F.
\end{equation}

Let \(t=|C\cap S|\). For every vertex $v$ of \(C\setminus S\), $|N_F(v)\cap C|=k$ by \eqref{eq:closed-neighbourhood-edges} and \(|C|=k+1\), and so $N_F(v)\setminus C=\emptyset$ by $\Delta(F)\le k$.
By \eqref{eq:closed-neighbourhood-edges}, $|N_F(u)\cap C|\ge k+1-t$ for \(u\in C\cap S\). 
Since \(\Delta(F)\le k\), $|N_F(u)\setminus C|\leq t-1$, and so 
\[
 e_F(C,W\setminus C)\le t(t-1)\le s(s-1).
\]
Choose \(d\in D\setminus C\), and let \(B\) be the part of \(G_d\) containing \(C\). Then \(|B\setminus C|\ge k-2>s^2\). At most
\(s\) vertices in $B\setminus C$ belong to $S$. Since $e_F(C,W\setminus C)\le s(s-1)$, $|\{u\in B\setminus C:N_F(u)\cap C\not=\emptyset\}|\leq s(s-1)$. 
We may therefore choose \(v\in B\setminus(C\cup S)\) with \(N_F(v)\cap C=\varnothing\).
For every \(z\in C\), we have \(avz\in H\) by \(N_F(v)\cap C=\varnothing\), and \(vz\notin G_d\) by $C\subseteq B$.
Since \(v\notin S\), it follows that \(dvz\notin H\). Hence \(C\subseteq M(dv)\), contradicting \(|C|=k+1>|M(dv)|\).

Thus some \(G_d\) contains an odd \(b\)--\(c\) path.
\end{proof}

By Lemma~\ref{lem:short}, choose such a path \(b=p_0,p_1,\ldots,p_\ell=c\) with \(\ell\le15\) in $G_d$ for some $d\in D$.
Since \(abc\notin H\), $bc\not\in H(a)$, and so \(\ell\ge3\). Define
\begin{equation}\label{eq:alternating-decompositions}
 \begin{aligned}
 \cD_0&=\{dp_ip_{i+1}:0\le i<\ell,\ i\text{ even}\}
       \cup\{ap_ip_{i+1}:0\le i<\ell,\ i\text{ odd}\},\\
 \cD_1&=\{ap_ip_{i+1}:0\le i<\ell,\ i\text{ even}\}
       \cup\{dp_ip_{i+1}:0\le i<\ell,\ i\text{ odd}\}
       \cup\{dbc\}.
 \end{aligned}
\end{equation}
Each path edge occurs once on each side, and each internal path vertex uses its pairs to \(a,d\) once on each side. At the endpoints, the additional pairs on the second side are exactly \(ab,ac,bc\). Hence
$$\partial\cD_1=\partial\cD_0\dcup K_{abc}.$$
Take \(A_T=\partial\cD_0\). Since each of $\cD_0$ and $\cD_1$ consists of pair-disjoint triples of \(H\), $H$ has a $K_3$-absorber $A_T$ for $K_{abc}$. Since \(a,d\notin S\) and the path avoids \(K_S\), we have \(A_T\cap K_S=\varnothing\). By (\ref{eq:alternating-decompositions}), \(e(A_T)=3\ell\le45\) and \(|\supp(A_T)\setminus T|\le\ell\le15\).
\end{proof}

The $4k+3$ case follows readily from the $4k+1$ case.
\begin{lemma}\label{lem:pivot34}
Let $k$ be an integer and \(H\) be a $3$-uniform hypergraph on \(n=4k+3\) vertices with \(\delta_2(H)\ge3k+1\). Let \(S\subseteq V(H)\) satisfy \(k\ge100(|S|+4)^2\).
If a triple \(T\not\subseteq S\), then \(H\) has a $K_3$-absorber \(A\) for \(K_T\) such that
\[
 A\cap K_S=\varnothing,\text{   } e(A)\le45 \ \text{ and }\ |\supp(A)\setminus T|\le15.
\]
\end{lemma}
\begin{proof}
Since \(k\ge100(|S|+4)^2\), $|V(H)\setminus(S\cup T)|\geq2$. Choose distinct \(x,y\in V(H)\setminus(S\cup T)\), and put \(H'=H-\{x,y\}\). Then
\[
 |V(H')|=4k+1\ \text{ and }\ \delta_2(H')\ge\delta_2(H)-2\ge3k-1.
\]
Apply Lemma~\ref{lem:pivot} to \(H'\) with the same \(S,T\). The resulting \(H'\)-absorber is an \(H\)-absorber with the required avoidance and size bounds.
\end{proof}


\begin{theorem}\label{thm:local}
Let \(H\) be a $3$-uniform hypergraph on \(n=4k+1\) or \(n=4k+3\) vertices with \(\delta_2(H)\ge3n/4-2\).
If \(T\subseteq S\subseteq V(H)\), \(|T|=3\), \(s=|S|\) and \(k\ge100(s+4)^2\), then \(H\) has a $K_3$-absorber \(A_T\) for \(K_T\) such that
\[
 A_T\cap K_S=\varnothing,\ \ e(A_T)\le54\ \text{ and }\  |\supp(A_T)\setminus T|\le18.
\]
In particular, the size bounds do not depend on \(s\).
\end{theorem}
\begin{proof}
For \(T\in H\), use the empty graph. Otherwise write \(T=abc\), and
count ordered triples of distinct vertices \((p,q,x)\) outside \(S\)
such that
$$abp, apq, aqc, xbp, xpq, xqc\in H.$$
Choose successively
\[
 \begin{split}
 p&\in N_H(ab)\setminus S,\\
 q&\in N_H(ac)\cap N_H(ap)\setminus S, \text{ and }\\
 x&\in N_H(bp)\cap N_H(pq)\cap N_H(cq)\setminus S.
 \end{split}
\]
The neighbour conditions themselves enforce distinctness. Let \(D_0=\delta_2(H)\). The numbers of choices for $p$, $q$, and $x$ are at least \(D_0-s\), \(2D_0-n-s\), and \(3D_0-2n-s\), respectively. The hypothesis on \(k\) makes these bounds at least \(0.7n,0.4n,0.2n\). Thus more than \(n^3/20\) choices exist, and some \(x\notin S\) has more than \(n^2/20\) associated pairs \((p,q)\).

Fix \(x\), and apply Lemma~\ref{lem:pivot} when \(n=4k+1\), or Lemma~\ref{lem:pivot34} when \(n=4k+3\), to \(xbc\) with the same protected set \(S\), obtaining \(A'\). Note that $\supp(A')$ together with \(\{x,b,c\}\) has at most $18$ vertices. At most \(36n\) of the candidate pairs meet these vertices. Since \(n>720\), \(n^2/20>36n\), and so we can choose a remaining pair \((p,q)\).
Put
\[
 Q=\{bp,pq,qc,ap,aq,xp,xq\},\  O=\{ab,ac\}\ \text{ and } N=\{xb,xc\}.
\]
Note that
\[
 Q\dcup N=\partial\{xbp,apq,xqc\}\ \text{ and }\
 Q\dcup O=\partial\{abp,xpq,aqc\}.
\]
Since the pairs of \(Q\) have a fresh endpoint \(p\) or \(q\), $A'\cap Q=\emptyset$. As \(A'\) avoids \(K_{xbc}\), $A'\cap N=\emptyset$.
Set $$A_T=Q\dcup N\dcup A'.$$
For \(A_T\), use $xbp,apq,xqc$ and a decomposition of \(A'\). For \(A_T\dcup K_{abc}=Q\dcup N\dcup A'\dcup O\dcup\{bc\}\), use $abp,xpq,aqc$ and a decomposition of \(A'\dcup K_{xbc}\).
Since \(A'\) avoids \(K_S\) and every pair of \(Q\cup N\) has an endpoint outside \(S\), \(A_T\) avoids \(K_S\).
Its size is at most \(9+45=54\), and it uses at most \(3+15=18\) auxiliary vertices.
\end{proof}

Theorem \ref{thm:local} combines the two cases $n=4k+3$ and $n=4k+1$, and gives a uniform absorber for any prescribed triple. The following corollary extends it to any graph $D$ that admits a $K_3$-decomposition.

\begin{corollary}\label{cor:triangle-replacement}
For every pair of fixed positive integers \(s,t\), the following holds for all sufficiently large odd \(n\). Let \(H\) be an \(n\)-vertex \(3\)-uniform hypergraph with \(\delta_2(H)\ge3n/4-2\), and let \(B,X\subseteq V(H)\) satisfy \(|B|\le t\) and \(|X|\le s\).
There is a graph \(R\) such that
\[
 R\cap K_{B\cup X}=\varnothing,\qquad
 e(R)\le54\binom{|X|}{3},
\]
and \(H\) has a \(K_3\)-decomposition of \(R\dcup D\) for every graph \(D\subseteq K_X\) admitting a triangle decomposition.
In particular, \(H\) has a $K_3$-decomposition of \(R\). The edge bound is independent of \(t\).
\end{corollary}
\begin{proof}
Process the triples \(T\in\binom X3\) in any order. Apply Theorem~\ref{thm:local} to \(T\), with protected set
\[
 S_T=B\cup X\cup\bigcup_{T'\text{ processed earlier}}\supp(A_{T'}),
\]
to obtain a \(K_3\)-absorber \(A_T\) for \(K_T\) with at most \(54\) edges in \(H\). Every protected set has size at most \(t+s+108\binom s3\), since a graph with at most \(54\) edges has at most \(108\) nonisolated vertices. Thus all applications are valid for sufficiently large odd \(n\). By the definition of $S_T$, the absorbers are pairwise edge-disjoint and avoid \(K_{B\cup X}\). Set
\[
 R=\mathop{\dcup}_{T\in\binom X3}A_T.
\]
Given a triangle decomposition \(\cD\) of \(D\), use a \(K_3\)-decomposition of \(A_T\dcup K_T\) in \(H\) for each \(T\in\cD\), and a \(K_3\)-decomposition of \(A_T\) in \(H\) for every other triple. These decompositions are pairwise edge-disjoint and together cover \(R\dcup D\). Note that the case \(D=\varnothing\) gives a \(K_3\)-decomposition of \(R\) in \(H\).
\end{proof}

\subsection{A $K_3$-absorber for triangle-divisible graphs}

Corollary \ref{cor:triangle-replacement} applies only when the graph to be absorbed already admits a triangle decomposition. To prove Theorem \ref{thm:universal}, the following lemma constructs a template \(B_L\) such that both \(B_L\) and \(B_L\cup L\) admit triangle decompositions for every triangle-divisible graph \(L\).

\begin{lemma}\label{lem:template}
For every triangle-divisible graph \(L\) on a prescribed vertex set \(U\), there is a graph \(B_L\) such that \(B_L\cap K_U=\varnothing\) and both \(B_L\) and \(B_L\dcup L\) have $K_3$-decompositions. All auxiliary vertices may be chosen new, and
\[
 e(B_L)\le9e(L)\ \text{ and }\ |V(B_L)\setminus U|\le3e(L).
\]
\end{lemma}
\begin{proof}
If \(L\) is empty, then take \(B_L=\varnothing\). Otherwise, put \(e=e(L)>0\), and let \(c\) be the number of nontrivial components of \(L\). The isolated vertices of \(L\) are left untouched. Choose one vertex \(w_j\) from each nontrivial component, and introduce new vertices \(y,q_1,\ldots,q_c\).
Set
\[
 Q=\bigcup_{j=1}^c K_{\{w_j,y,q_j\}} \ \text{ and }\ G=L\dcup Q.
\]
Note that \(Q\) has a $K_3$-decomposition and avoids \(K_U\), and the number of edges in $G$ is \(h=e+3c\equiv0\pmod3\). Since \(G\) is connected on its nonisolated vertices and has all degrees even, there is an Euler tour \(u_0u_1\cdots u_h\) of \(G\), where \(u_h=u_0\) by Lemma \ref{lem:euler_tour}.

Choose some new vertices \(z_0,\ldots,z_{h-1}\) that form the cycle
\(C=z_0z_1\cdots z_{h-1}z_0\), and set $z_h=z_0$ and
\[
 W=\bigcup_{i=0}^{h-1}\{u_iz_i,u_{i+1}z_i\}.
\]
Claim that there are two triangle decompositions
\begin{equation}\label{eq:template-transfers}
 \begin{aligned}
 W\dcup G=\partial\{u_iu_{i+1}z_i:0\le i<h\}\ \text{ and }\ W\dcup C=\partial\{u_{i+1}z_iz_{i+1}:0\le i<h\}.
 \end{aligned}
\end{equation}
Indeed, each edge of \(G\) appears once along the Euler circuit, and each of the two edges of \(W\) incident with a given \(z_i\) appears once in each indicated decomposition.

Write \(h=3r\). 
For a further new vertex \(x\), define
\[
 P=\bigcup_{j=0}^{r-1}K_{\{x,z_{3j},z_{3j+2}\}}.
\]
Note that $P$ has the displayed triangle decomposition, and
\begin{equation}\label{eq:cycle-absorber}
 P\dcup C
 =\partial\bigl(\{z_{3j}z_{3j+1}z_{3j+2}:0\le j<r\}
       \cup\{xz_{3j+2}z_{3j+3}:0\le j<r\}\bigr).
\end{equation}
The first family uses the two cycle edges within each block and the chord \(z_{3j}z_{3j+2}\); the second uses the cycle edges between consecutive blocks and all edges incident with \(x\). Since \(h\ge6\), the chords are distinct from the cycle edges, and the displayed families
are pairwise edge-disjoint.

Set \(B_L=Q\dcup W\dcup C\dcup P\). Equations
\eqref{eq:template-transfers} and \eqref{eq:cycle-absorber} give triangle
decompositions through the two identities
\[
 B_L=Q\dcup(W\dcup C)\dcup P\ \text{ and }\ B_L\dcup L=(W\dcup G)\dcup(C\dcup P).
\]
Since every edge of \(B_L\) has a new endpoint, \(B_L\cap K_U=\varnothing\). Every nontrivial component of an even-degree simple graph has at least three edges, so \(c\le e/3\). Consequently,
\[
 e(B_L)=3c+4h=4e+15c\le9e.
\]
The number of auxiliary vertices is \(c+1+h+1=e+4c+2\le3e\) by using \(e\ge3\).
\end{proof}

\begin{theorem}\label{thm:universal}
For every positive integer \(m_*\), there is a constant \(C=C(m_*)\) with the following property. For every fixed positive integer \(t\), the assertion holds for all sufficiently large odd \(n\):
if $H$ is a 3-uniform hypergraph on $n$ vertices with \(\delta_2(H)\ge3n/4-2\), and
\[
 U\subseteq B\subseteq V(H),\ |U|\le m_*\ \text{and }\ |B|\le t,
\]
then there is a graph \(A\) with \(e(A)\le C\) and \(A[B]=\varnothing\), such that \(H\) has \(K_3\)-decompositions of \(A\) and \(A\dcup L\) for every triangle-divisible \(L\subseteq K_U\).
\end{theorem}
\begin{proof}
Let \(\mathcal L\) be the family of all triangle-divisible subgraphs of \(K_U\). For each \(L\in\mathcal L\), choose a template \(B_L\) from Lemma~\ref{lem:template}, using mutually disjoint sets of auxiliary vertices outside \(B\). Set
\[
 D=\mathop{\dcup}_{L\in\mathcal L}B_L,\ \text{ and }\
 X=U\cup\bigcup_{L\in\mathcal L}V(B_L).
\]
The templates $B_L$, $L\in\mathcal L$, are pairwise edge-disjoint because they avoid \(K_U\) and have disjoint auxiliary vertex sets. Moreover, since all auxiliary vertices are outside \(B\), \(D[B]=\varnothing\).
The graph \(D\) has a $K_3$-decomposition. For any fixed \(L\in\mathcal L\), use a decomposition of \(B_L\dcup L\) and decompositions of all other templates to obtain a $K_3$-decomposition of \(D\dcup L\).

Put
\[
 E_*:=\binom{m_*}{2}2^{\binom{m_*}{2}} \ \text{ and }\
 s_*:=m_*+3E_*.
\]
Since \(\sum_{L\in\mathcal L}e(L)\le E_*\), it follows from Lemma~\ref{lem:template} that
\[
 e(D)\le9E_* \ \text{ and }\ |X|\le s_*.
\]
For sufficiently large \(n\), all auxiliary vertices of the templates can be placed outside \(B\). 
Applying Corollary~\ref{cor:triangle-replacement} with \(s=s_*\), there is a graph \(R\) avoiding \(K_{B\cup X}\) with \(e(R)\le54\binom{|X|}{3}\).
Set $$A=D\dcup R.$$ Recall that both \(D\subseteq K_{X}\) and \(D\dcup L\subseteq K_{X}\) admit $K_3$-decompositions.
Corollary~\ref{cor:triangle-replacement} implies that $H$ has $K_3$-decompositions of \(A\) and \(A\dcup L\), and $R\cap K_B=\emptyset$.
Since \(D[B]=\varnothing\), \(A[B]=\varnothing\). Take
\[
 C(m_*)=\max\left\{1,\,9E_*+54\binom{s_*}{3}\right\}.
\]
Then $e(A)\leq C(m_*)$ and this bound depends only on \(m_*\).
\end{proof}

\section{A fractional Steiner triple system}\label{sec:fractional}
Lemma \ref{lem:weights} provides a fractional Steiner triple system with every hyperedge receiving weight of order $1/N$. To control the weight of every hyperedge, Lemma \ref{lem:demands} establishes a fractional realization result with variable edge demands, where the demands compensate for an initial uniform weight and for the different numbers of good subsets containing each edge.
We follow a strategy in \cite{DP26} to prove Lemma \ref{lem:demands}. A crucial step relies on the following Farkas' Lemma \cite{farkas}, which is one of the foundational results in polyhedral combinatorics and linear programming.
\begin{lemma}[Farkas' Lemma \cite{farkas}]\label{lem:farkas}
The matrix equation $Ax = b$ has a nonnegative solution $x\ge 0$ if and only if there does not exist a vector $y$ such that $A^T y \ge 0$ and $b^T y<0$.
\end{lemma}

For \(t\in\R\), put \(t_+=\max\{t,0\}\), and define
\[
 L_s(x,y)=\frac{s-1}{x}+\frac{(y-1)_+}{s+1-y}
 +(x-1)_+\left(\frac1y-\frac1x+\frac1{s+1-x}\right).
\]

\begin{lemma}\label{lem:scalar}
For \(0<y\le x\le4\), \(L_4(x,y)\ge41/20\). For \(s=400/101\) and \(0<y\le x<s\), \(L_s(x,y)>201/100\).
\end{lemma}
\begin{proof}
If \(x\le1\), then \(L_4(x,y)=3/x\ge3\). If \(y\le1<x\), then
\[
 L_4(x,y)\ge\frac{3}{x} + (x-1)\left(1 - \frac1x + \frac{1}{5-x}\right)=\frac4x+x-2+\frac{x-1}{5-x}.
\]
For \(1<x\le3/2\), the decreasing function \(4/x+x\) is at least \(25/6\), and so \(L_4(x,y)\ge13/6\geq 41/20\).
For \(3/2\le x\le4\), \(4/x+x\ge4\) and \((x-1)/(5-x)=4/(5-x)-1\ge1/7\). Hence \(L_4(x,y)\ge15/7\geq 41/20\).

For \(1<y\le x\le4\),
\[
 L_4(x,y)=\frac4x+\frac{x-1}{y}+\frac4{5-x}+\frac4{5-y}-3.
\]
Applying the Cauchy--Schwarz inequality to $(\sqrt{\frac{x-1}{y}},\sqrt{\frac{4}{5-y}})$ and $(\sqrt{y},\sqrt{5-y})$, $5(\frac{x-1}{y} + \frac{4}{5-y}) \ge(\sqrt{x-1}+2)^2$. That is,
\[
 \frac{x-1}{y}+\frac4{5-y}\ge\frac{(\sqrt{x-1}+2)^2}{5}.
\]
Set $$u=\sqrt{x-1}\ \text{ and }\ Q(u)=\frac4{1+u^2}+\frac4{4-u^2}+\frac{(u+2)^2}{5}.$$
To prove $L_4(x,y)\ge 41/20$ for any \(1<y\le x\le4\), it remains to show that $Q(u) \ge101/20$ for any $u\in (0,\sqrt{3}]$.

For \(0\le u\le1/2\), note that
\(4/(1+u^2)\ge4-4u^2\) and \(4/(4-u^2)\ge1+u^2/4\). Then
\[
 Q(u)\ge\frac{29}{5}+\frac{4u}{5}-\frac{71u^2}{20}\ge\min\left\{\frac{29}{5},\frac{85}{16}\right\}=\frac{85}{16}>\frac{101}{20}.
\]
For \(1/2\le u\le1\), since $4/(1+u^2)-(3-u^2)=(1-u^2)^2/(1+u^2)\geq0$ and \(4/(4-u^2)\ge1+u^2/4\),
\[
 Q(u)\ge(3-u^2)+\left(1+\frac{u^2}{4}\right)+\frac{(u+2)^2}{5}=\frac{24}{5}+\frac{4u}{5}-\frac{11u^2}{20}
 \ge\min\left\{\frac{81}{16},\frac{101}{20}\right\}=\frac{101}{20}.
\]
For \(1\le u\le13/12\), $(u+2)^2/5$ is increasing, and so \((u+2)^2/5\ge9/5\). Note that
\[
 \frac4{1+u^2}+\frac4{4-u^2}
 =\frac{20}{(1+u^2)(4-u^2)}
 \ge\frac{414720}{127391}>\frac{13}{4},
\]
where the second inequality holds since $(1+u^2)(4-u^2)$ is increasing for \(1\le u\le13/12\).
Then \(Q(u)\ge13/4+9/5=101/20\).
For \(13/12\le u\le\sqrt3\), $(u+2)^2/5\ge 1369/720$, and by applying the Cauchy--Schwarz inequality to $(\frac{2}{\sqrt{1+u^2}},\frac{2}{\sqrt{4-u^2}})$ and $(\sqrt{1+u^2},\sqrt{4-u^2})$,
\[
\frac{4}{1+u^2} + \frac{4}{4-u^2} \ge \frac{16}{5}.
\]
Then \(Q(u)\ge3673/720>101/20\).
To sum up, \(Q(u)\geq101/20\) for $u\in(0,\sqrt{3}]$. 

Let \(s=400/101\).
If \(x\le7/5\), then by $(y-1)_+\geq0$ and $(x-1)_+\geq0$,
\[
 L_s(x,y)\ge\frac{s-1}{x}\ge\frac{1495}{707}>\frac{201}{100}.
\]
For \(x>7/5\), since $(y-1)_+/(s+1-y)\geq(y-1)_+/(5-y)$ and $(x-1)_+/(s+1-x)\geq(x-1)_+/(5-x)$, $ L_s(x,y)- L_4(x,y)\geq(s-4)/x$. Thus
\[
 L_s(x,y)\ge L_4(x,y)-\frac{4-s}{x}
 >\frac{41}{20}-\frac{20}{707}>\frac{201}{100}.
\]
This completes the proof.
\end{proof}

\begin{lemma}\label{lem:demands}
Let \(J\) be a \(3\)-uniform hypergraph on \(q\) vertices with \(d_J(xy)\ge299q/400\) for every \(xy\in \partial J\).
For any \(b:\partial J\longrightarrow[200/201,1]\), there are nonnegative weights \(\lambda(T)\), \(T\in J\), such that $\sum_{T\in J:x,y\in T}\lambda(T)=b(xy)$ for any $xy\in\partial J$.
\end{lemma}
\begin{proof}
Let $A$ be the edge--hyperedge incidence matrix of $J$, whose rows are indexed by the edges of $\partial J$ and columns by the hyperedges of $J$. By Lemma \ref{lem:farkas}, a nonnegative solution to $A\lambda=b$ exists if and only if $A^T w\ge 0$ implies $b^T w\ge 0$.
Thus it suffices to prove \(\sum_{xy\in\partial J} b(xy)w(xy)\ge0\) whenever
\begin{equation}\label{eq:dual}
 w(ab)+w(ac)+w(bc)\ge0\ \text{ for any }\ abc\in J.
\end{equation}

Let \(a=101q/400\), $\kappa=q+a$ and $F=\{xy\in \partial J:w(xy)<0\}$ be the graph of negative edges. 
Write $r_z=d_F(z)$. If $F$ has no edges, then there is nothing to prove. Suppose that $e(F)>0$ in the following.
Claim that for every $xy\in F$,
\begin{equation}\label{eq:rx+ry}
r_x + r_y \le \kappa.
\end{equation}
Indeed, note that $w(xz)<0$ and $w(yz)<0$ for every $z\in N_F(x)\cap N_F(y)$. By \eqref{eq:dual} and $xy\in F$, $xyz\notin J$. Hence
$|N_F(x)\cap N_F(y)|\le q-d_J(xy)\le a.$ Since $|N_F(x)\cup N_F(y)|\le q$, it follows that $r_x + r_y=|N_F(x)\cup N_F(y)|+|N_F(x)\cap N_F(y)|\le \kappa$.

To prove $\sum_{xy\in\partial J}b(xy) w(xy)\ge 0$, we use a discharging rule to move charge such that every edge has nonnegative weight. The discharging rule contains the following two steps:

\paragraph{Initial allocation.}
For each positive edge $xy$, split its weight into two halves, one for each endpoint. If $r_x>0$, allocate
$$\frac{w(xy)}{2r_x}$$
to each negative edge incident with $x$. If $r_x=0$, retain this half on $xy$. Treat the half corresponding to $y$ in the same way. A zero-weight edge sends nothing. Note that the total allocated by a positive edge is at most its weight.

\paragraph{Local adjustment.}
Suppose that $xyz\in J$, $xy$ is positive, and both $xz$ and $yz$ are negative. Combine the two allocations from $xy$ to $xz$ and $yz$, whose sum is
\[
\frac{w(xy)}{2}\left(\frac{1}{r_x}+\frac{1}{r_y}\right),
\]
and redistribute this sum to $xz$ and $yz$ in the ratio $|w(xz)|:|w(yz)|$. Every other initial allocation remains unchanged. These adjustments are well defined and preserve total allocated weight: a positive edge $xy$ together with an incident negative edge $xz$ uniquely determines the possible adjusting hyperedge $xyz$. Thus no initial allocation participates in two adjustments.

Fix $f=uv\in F$ and write $\alpha=-w(uv)>0$. Suppose that $r_u\ge r_v$ without loss of generality.
Note that $\kappa-r_v\geq r_u>0$ and $\kappa-r_u\geq r_v>0$ by \eqref{eq:rx+ry} and $uv\in F$.
Partition $N_J(uv)$ into the following three sets:
\[
\begin{aligned}
A&=\{z\in N_J(uv):w(uz)\ge 0,\;w(vz)\ge 0\},\\
B&=\{z\in N_J(uv):w(uz)>0,\;w(vz)<0\},\\
C&=\{z\in N_J(uv):w(uz)<0,\;w(vz)>0\}.
\end{aligned}
\]
Put $a_0=|A|$, $b_0=|B|$ and $c_0=|C|$. Claim that
\begin{equation}\label{eq:estimate_abc}
a_0+b_0+c_0\ge q-a,\quad b_0\ge (r_v-a)_+\ \text{ and }\ c_0\ge (r_u-a)_+.
\end{equation}
Indeed, since $A, B$ and $C$ form a partition of $N_J(uv)$, the first inequality holds. Note that $|B|=|N_F(v)\cap N_J(uv)|\geq|N_F(v)|+|N_J(uv)|-q\geq r_v-a$ and $|C|=|N_F(u)\cap N_J(uv)|\geq|N_F(u)|+|N_J(uv)|-q\geq r_u-a$. Since $|B|,|C|\geq0$, the last two inequalities hold.

For $z\in A$, since $uvz$ has only one negative edge, the allocations from $uz$ and $vz$ to $uv$ are not adjusted. They total
\[
\frac{w(uz)}{2r_u}+\frac{w(vz)}{2r_v}\ge \frac{w(uz)+w(vz)}{2r_u}\ge \frac{\alpha}{2r_u},
\]
where the first inequality holds since $r_u\ge r_v$ and the second inequality holds by \eqref{eq:dual}.

For $z\in B$, put $\beta=-w(vz)>0$. After the adjustment, the amount sent from $uz$ to $uv$ is
\[
\begin{aligned}
\frac{\alpha}{\alpha+\beta}\frac{w(uz)}{2}\left(\frac{1}{r_u}+\frac{1}{r_z}\right)
\ge \frac{\alpha}{2}\left(\frac{1}{r_u}+\frac{1}{r_z}\right)
\ge \frac{\alpha}{2}\left(\frac{1}{r_u}+\frac{1}{\kappa-r_v}\right)>0,
\end{aligned}
\]
where the first and second inequalities use \eqref{eq:dual} and \eqref{eq:rx+ry}, respectively. 
Similarly, for $z\in C$, the amount sent from $vz$ to $uv$ is at least
\[
\frac{\alpha}{2}\left(\frac{1}{r_v}+\frac{1}{\kappa-r_u}\right)>0.
\]
Let $R(uv)$ be the total received by a negative edge $uv$ after all adjustments. Consequently
\begin{equation}\label{eq:2R(uv)/alpha}
\begin{aligned}
\frac{2R(uv)}{\alpha}
&\ge \frac{a_0}{r_u}+b_0\left(\frac{1}{r_u}+\frac{1}{\kappa-r_v}\right)+c_0\left(\frac{1}{r_v}+\frac{1}{\kappa-r_u}\right)\\
&=\frac{a_0+b_0+c_0}{r_u}+\frac{b_0}{\kappa-r_v}+c_0\left(\frac{1}{r_v}-\frac{1}{r_u}+\frac{1}{\kappa-r_u}\right)\\
&\ge \frac{q-a}{r_u}+\frac{(r_v-a)_+}{\kappa-r_v}+(r_u-a)_+\left(\frac{1}{r_v}-\frac{1}{r_u}+\frac{1}{\kappa-r_u}\right),
\end{aligned}
\end{equation}
where the last inequality follows from \eqref{eq:estimate_abc}, since all three coefficients are positive.

Let $s=400/101$, $x=r_u/a$ and $y=r_v/a$. Since $1\le r_v\le r_u\le q-1$, $0<y\le x\le s$. The last expression in \eqref{eq:2R(uv)/alpha} is $L_s(x,y)$.
It follows from Lemma \ref{lem:scalar} that $R(uv)\ge (201/200)\alpha$.
Summing gives \(P\ge(201/200)M\), where \(P=\sum_{xy\in \partial J:w(xy)>0}w(xy)\) is the sum of positive weights and \(M=\sum_{xy\in \partial J:w(xy)<0}|w(xy)|\) the sum of the absolute values of negative weights. Therefore \(\sum_{xy\in \partial J} b(xy)w(xy)\ge(200/201)P-M\ge0\), as required.
\end{proof}

A {\em fractional Steiner triple system} in $H$ is a function $\psi: H \to [0,1]$ satisfying
$$\sum_{\substack{T\in H: x,y\in T}} \psi(T) = 1\ \ \text{for every } xy\in \partial H.$$

\begin{lemma}\label{lem:weights}
There are absolute constants \(C_0,N_1\) such that, if \(J\) has \(N\ge N_1\) vertices and \(d_J(xy)\geq599N/800\) for every $xy\in\partial J$,
then there is a fractional Steiner triple system $w$ satisfying $\frac1{C_0N}\le w(T)\le\frac{C_0}{N}$ for any $T\in E(J)$.
\end{lemma}
\begin{proof}
Set \(h=10^8\), \(\theta=\alpha=10^{-3}\), $C_0=3h$ and $N_1=16h$, and assume \(N\ge N_1\). Call an \(h\)-set \(S\) {\em good} if
\[
 d_{J[S]}(xy)\ge\frac{299h}{400}\ \text{ for every }xy\in \partial J\cap\binom S2.
\]
Note that \(\partial(J[S])=(\partial J)[S]\) for any good set $S$. Let \(S\) be a uniformly random \(h\)-set of $V(J)$, and fix \(xy\in\partial J\).

Claim that $\Pr(S\text{ is not good}\mid x,y\in S)<\theta$. Indeed, fix \(uv\in\partial J\), independently of the random choice of \(S\), and let $A=\{x,y\}\cup \{u,v\}$ and $Y=|N_J(uv)\cap(S\setminus A)|$. Note that $r=|A|\leq4$. Conditional on \(A\subseteq S\), the set \(S\setminus A\) is a uniformly random \((h-r)\)-element subset of \(V(J)\setminus A\). Thus $Y$ has a hypergeometric distribution with parameters \(N-r,h-r,|N_J(uv)\setminus A|\). Then
\begin{equation}
\begin{aligned}
\mathbb E[Y|A\subseteq S]&=(h-r)\frac{|N_J(uv)\setminus A|}{N-r}\ge(h-4)\frac{d_J(uv)-4}{N}\ge(h-4)\left(\frac{599}{800}-\frac4N\right)\ge\frac{599h}{800}-4.\notag
\end{aligned}
\end{equation}
It follows from Lemma~\ref{lem:concentration} (i) that
$$\Pr\Big(Y<\frac{299h}{400}\Big|A\subseteq S\Big)\leq\Pr\Big(\mathbb EY-Y>\frac{h}{1600}\Big|A\subseteq S\Big)\leq 2e^{-2(h/1600)^2/(h-r)}\leq 2e^{-h/1280000}.$$
Since $d_{J[S]}(uv)\ge Y$, $$\Pr\Big(d_{J[S]}(uv)<\frac{299h}{400}\Big|A\subseteq S\Big)\leq \Pr\Big(Y<\frac{299h}{400}\Big|A\subseteq S\Big).$$
By the union bound,
\[
\begin{aligned}
&\Pr(S\text{ is not good}\mid x,y\in S)\\
&\quad\le\sum_{uv\in\partial J}\Pr(u,v\in S\mid x,y\in S)\,\Pr\!\left(d_{J[S]}(uv)<\frac{299h}{400}\,\middle|\,A\subseteq S\right)\\
&\quad\le2e^{-h/1280000}\sum_{uv\in\partial J}\Pr(u,v\in S\mid x,y\in S)\\
&\quad=2e^{-h/1280000}\,\mathbb E\!\left[\left|\partial J\cap\binom S2\right|\,\middle|\,x,y\in S\right]\\
&\quad\le2\binom h2e^{-h/1280000}<\theta.
\end{aligned}
\]

Let \(D_*=\binom{N-2}{h-2}\), \(D_0=(1-\theta)D_*\), and let \(M_{x,y}\) be the number of good sets containing \(x,y\). Then \(D_0\le M_{xy}\le D_*\).
Give every hyperedge in $J$ initial weight \(\alpha/N\), and put
\[
 b(xy)=\left(1-\frac{\alpha d_J(xy)}N\right)\frac{D_0}{M_{xy}}.
\]
Then $1\geq b(xy)\ge(1-\alpha)(1-\theta)\ge1-\alpha-\theta\geq200/201$. That is, \(b(xy)\in[200/201,1]\).
For every good \(S\), by Lemma~\ref{lem:demands}, there are nonnegative weights \(\lambda_S(T)\), \(T\in J[S]\), such that $\sum_{T\ni x,y}\lambda_S(T)=b(xy)$ for any \(xy\in \partial (J[S])\).
Set
\[
 w(T)=\frac{\alpha}{N}+\frac1{D_0}\sum_{\substack{S\supset T\\ S\text{ good}}}\lambda_S(T).
\]
Then for any $xy\in\partial J$,
\[
\begin{aligned}
\sum_{T\in J:x,y\in T}w(T)&=\sum_{T\in J:x,y\in T}\Big(\frac{\alpha}{N}+\frac1{D_0}\sum_{\substack{S\supset T\\ S\text{ good}}}\lambda_S(T)\Big)
=\frac{\alpha d_J(xy)}{N}+\frac1{D_0}\sum_{\substack{S\text{ good}\\S\ni x,y}}\ \sum_{\substack{T\in J[S]\\T\ni x,y}}\lambda_S(T)\\
&=\frac{\alpha d_J(xy)}N+\frac1{D_0}\sum_{\substack{S\text{ good}\\S\ni x,y}}b(xy)=\frac{\alpha d_J(xy)}N+\frac{M_{xy}b(xy)}{D_0}=1.
\end{aligned}
\notag
\]
Since $0\leq\lambda_S(T)\le 1$,
\[
 \frac1{1000N}\le w(T)\le\frac{\alpha}{N}+\frac{\binom{N-3}{h-3}}{(1-\theta)\binom{N-2}{h-2}}\le\frac{3h}{N}.
\]
This completes the proof.
\end{proof}

\section{Approximate triangle decompositions}\label{sec:approx}

A $3$-uniform hypergraph $J$ {\em is a \(K_3\)-packing} of a graph $G$ with {\em leave} $L$ if $J$ is linear and $\partial J=G-L$.
A $3$-uniform hypergraph $H$ {\em has a \(K_3\)-packing of a graph $G$} with {\em leave} $L$ if there is a subhypergraph $H'\subseteq H$ such that $\partial H'=G\setminus L$ and $H'$ is linear.

The aim of this section is to obtain a \(K_3\)-packing of a graph $K_N-E$ whose leave has small maximum degree. Lemma \ref{lem:approx} provides a \(K_3\)-packing of a graph $K_N-E$ with few uncovered edges by using a fractional Steiner triple system. We then apply Lemma \ref{lem:matching} in Lemma \ref{lem:clean} to modify the initial packing, eliminating edges at vertices of large leave degree while controlling the increase in leave degree at other vertices.

\begin{lemma}\label{lem:approx}
For any $\eta>0$, there exists $N_0$ such that the following holds for any $N\ge N_0$. If \(J\) is a 3-uniform hypergraph on \(N\) vertices such that \(d_J(xy)\geq599N/800\) for any $xy\in\partial J$, then $J$ has a $K_3$-packing of $\partial J$ leaving at most \(\eta N^2\) edges uncovered.
\end{lemma}
\begin{proof}
Let $C_0$ and $N_1$ be as in Lemma \ref{lem:weights}. Let $\gamma = \gamma(3,2,\eta) > 0$ and $d_0 = d_0(3,2,\eta)$ be as in Theorem \ref{thm:Pippenger_cover}. Take an integer $N_0$ such that $N_0\geq\max\{N_1,C_0^2,d_0^2,1/\gamma^8\}$ and $2N_0^2e^{-N_0^{1/4}/3}<1$.

By Lemma~\ref{lem:weights}, there are weights $w(T)$, $T\in J$, satisfying $\sum_{x,y\in T}w(T)=1$ for any $xy\in \partial J$ and $\frac{1}{C_0N}\leq w(T)\le \frac{C_0}{N}$ for any $T\in J$.

Construct an auxiliary hypergraph on \(\partial J\) with hyperedge \(\{ab,ac,bc\}\) for each \(abc\in J\). Keep this hyperedge \(\{ab,ac,bc\}\) independently with probability \(\sqrt N\,w(abc)\), which is at most one.
Note that every auxiliary vertex has expected degree \(\sqrt N\). Fix any auxiliary vertex $ab$. Let $X$ be the degree of $ab$ in the auxiliary hypergraph. Let $\varepsilon=N^{-1/8}$. By Lemma~\ref{lem:concentration} (ii),
$$\Pr(|X-\sqrt N|>\varepsilon\sqrt N)<2e^{-\varepsilon^2\sqrt N/3}=2e^{-N^{1/4}/3}.$$
A union bound over at most \(N^2\) pairs gives an outcome with all degrees \((1\pm\varepsilon)\sqrt N\).
Note that the auxiliary hypergraph is linear. That is, the codegree of two distinct auxiliary vertices is at most one.  Apply Theorem~\ref{thm:Pippenger_cover} with \(D=\sqrt N\) and Lemma \ref{lem:cover->matching}. Its matching leaves at most \(2\eta\binom{N}{2}\leq\eta N^2\) auxiliary vertices uncovered. Recall that an auxiliary hyperedge corresponds to a hyperedge in $J$ and a $K_3$ in $\partial J$, and an auxiliary vertex corresponds to an edge in $\partial J$. Thus $J$ has a $K_3$-packing of $\partial J$ leaving at most \(\eta N^2\) edges uncovered.
\end{proof}

A {\em proper edge colouring} of a graph $G$ is a map $c: G\rightarrow C$ with $c(e)\not= c(f)$ for any adjacent edges $e$ and $f$.
\begin{lemma}\label{lem:matching}
Let \(G\) have even order \(s\) and \(\delta(G)\geq3s/5\). Let \(N/2\le s\le N\) and \(t=\lceil20\log N\rceil\).
\begin{enumerate}
\item[$(1)$] For sufficiently large \(s\), a uniform chosen random perfect matching \(M\) satisfies \(\Pr(e\in M)\le10/s\) for every edge \(e\).
\item[$(2)$] If some edges are properly coloured with at most \(N\) colours, then, for sufficiently large \(N\), there is a perfect matching using each colour fewer than \(t\) times.
\end{enumerate}
\end{lemma}
\begin{proof}
Let \(F\) consist of \(j<t\) specified disjoint edges, and let \(uv\) be disjoint from \(F\). Let $\mathcal A=\{M:F\subseteq M, uv\in M\}$ and $\mathcal B=\{M:F\subseteq M, uv\not\in M\}$. For sufficiently large \(s\), $s/10\geq 2\lceil20\log 2s\rceil\geq2t$, and so $\delta(G-V(F))\geq3s/5-2j\geq s/2\geq |V(G-V(F))|/2$. By Dirac's theorem, $G-V(F)$ has perfect matchings, and so $|\mathcal A|+|\mathcal B|\geq1$. Note that $\Pr(uv\in M\mid F\subset M)=|\mathcal A|/(|\mathcal A|+|\mathcal B|)$.

Fix \(M\in\mathcal A\) (i.e., $uv\in M$), and write \(M(x)\) for the vertex matched to \(x\) in \(M\). For any vertex \(x\), put \(y=M(x)\). If \(ux,vy\in E(G)\) and \(x,y\notin V(F)\cup\{u,v\}\), then $M'=\bigl(M\setminus\{uv,xy\}\bigr)\cup\{ux,vy\}$ is a perfect matching belonging to \(\mathcal B\).
To count the admissible choices of \(x\), observe that \(y=M(x)\) and \(ux,vy\in E(G)\) are equivalent to $x\in N_G(u)\cap M(N_G(v))$, where \(M(S)=\{M(z):z\in S\}\). Since \(x\mapsto M(x)\) is a bijection,
$$|N_G(u)\cap M(N_G(v))|\ge d_G(u)+d_G(v)-s\ge \frac{s}{5}.$$
By \(x\notin V(F)\cup\{u,v\}\), the number of admissible choices is at least
\[
\frac{s}{5}-2j-2\ge \frac{s}{5}-2t-2\ge\frac{s}{10},
\]
where the last inequality holds for sufficiently large \(s\). Since $M\in\mathcal A$, \(x\notin V(F)\cup\{u,v\}\) implies \(y=M(x)\notin V(F)\cup\{u,v\}\). Thus for every matching in $\mathcal A$, there are at least $s/10$ matchings in $\mathcal B$.

Conversely, for every \(M'\in\mathcal B\), \(M'\) uniquely determines $x=M'(u)$ and $y=M'(v)$, and therefore uniquely determines the only possible original matching $M=\bigl(M'\setminus\{ux,vy\}\bigr)\cup\{uv,xy\}.$
This inverse operation may be invalid, but there is at most one valid preimage.

By double-counting the switchings from \(\mathcal A\) to \(\mathcal B\), $s|\mathcal A|/10\le |\mathcal B|.$
If \(\mathcal A\not=\varnothing\), then
\[
\Pr(uv\in M\mid F\subseteq M)=\frac{|\mathcal A|}{|\mathcal A|+|\mathcal B|}
\le \frac{1}{1+s/10}=\frac{10}{s+10}\le \frac{10}{s}.
\]
If \(\mathcal A=\varnothing\), then $ \Pr(uv\in M\mid F\subset M)=0$. To sum up,
\begin{equation}\label{eq:switchprob}
 \Pr(uv\in M\mid F\subset M)\le10/s
\end{equation}

$(1)$ Apply \eqref{eq:switchprob} with \(F=\emptyset\). For sufficiently large \(s\), \(\Pr(e\in M)\le10/s\).

$(2)$ For any $t$ disjoint edges $e_1,\dots,e_t$,
$$\Pr(e_1,\dots,e_t\in M)=\prod_{i=1}^t\Pr(e_i\in M\mid e_1,\dots,e_{i-1}\in M)\leq \Big(\frac{10}{s}\Big)^t.$$
Every colour class $E_c$ is a matching of size at most \(s/2\), so the probability of using it at least \(t\) times is at most
\[
 \binom{|E_c|}{t}(10/s)^t\le\binom{s/2}{t}(10/s)^t\le5^t/t!.
\]
Note that \(N5^t/t!\le N\Big(\frac{5e}{t}\Big)^t\leq N2^{-t}<1\) for sufficiently large \(N\). Thus there is a perfect matching using each colour fewer than \(t\) times.
\end{proof}


\begin{lemma}\label{lem:clean}
Fix \(\rho>0\). For sufficiently large odd \(N\), suppose that $H$ is a $3$-uniform hypergraph with \(\delta_2(H)\ge0.7499N\), and \(E\) is an even-degree graph with \(\Delta(E)\le10^{-4}N\). Then \(H\) has a $K_3$-packing of \(K_N-E\) whose leave \(L_0\) has even degrees and \(\Delta(L_0)\le\rho N\).
\end{lemma}
\begin{proof}
Choose a sufficiently small constant \(\eta>0\) in terms of \(\rho\), and let \(N\) be sufficiently large.
Put \(r=\Delta(E)\) and $J=\{abc\in H:ab,ac,bc\notin E\}$.
For every \(ab\notin E\),
\[
d_J(ab)\ge d_H(ab)-d_E(a)-d_E(b)
\ge 0.7497N>\frac{599N}{800}.
\]
Note that $J\subseteq H$ and \(\partial J=K_N-E\). By Lemma~\ref{lem:approx}, there is a \(K_3\)-packing \(\mathcal T\subseteq J\) whose leave \(L\) satisfies $e=e(L)\le\eta N^2$.
If \(e=0\), then the desired conclusion is obtained. For $e\not=0$, set
\[
q=\sqrt e,\ \ D=\{v:d_L(v)>q\}\ \text{ and }\ b=|D|.
\]
Note that $q\le\sqrt\eta\,N$ and $b\le2\sqrt\eta\,N$.
If \(b=0\), then \(\Delta(L)\le q\le\rho N\), and so the desired result follows. Hence assume \(b>0\).

We first describe the construction. Delete from \(\mathcal T\) every triangle meeting \(D\), and let
\[
Q_0=\{T\in\mathcal T:T\cap D=\varnothing\} \ \text{ and }\ R_0=K_N-E-\partial Q_0.
\]
The triangles in \(Q_0\) are called {\em old}. 
Set
\[
\lambda=\sqrt{bN}\ \text{ and }\
t=\lceil20\log N\rceil,
\]
and enumerate \(D=\{v_1,\ldots,v_b\}\). Every triangle added in the construction is marked as {\em protected} and remains intact throughout the process.
For each vertex \(z\), let \(\ell_i(z)\) count the old triangles \(abz\) deleted in the first \(i\) rounds to insert triangles of the form \(v_jab\). Initially, \(\ell_0(z)=0\). Let \(P_i\) denote the graph consisting of all edges covered by protected triangles after round \(i\), with \(P_0=\varnothing\).

Suppose that rounds \(1,\ldots,i-1\) have been completed. Let \(Q_{i-1}\) be the set of surviving old triangles, and let \(R_{i-1}\) be the current leave. Put
\[
W_i=N_{R_{i-1}}(v_i).
\]
For each \(ab\in\binom{W_i}{2}\) covered by a surviving old triangle \(abz\in Q_{i-1}\), colour \(ab\) by \(z\). Since \(Q_{i-1}\) is a \(K_3\)-packing, each colour class is a matching. Thus this is a proper partial edge-colouring with at most \(N\) colours.

Define
\[
Z_i=\{z:\ell_{i-1}(z)\ge\lambda\},
\]
and let \(C_i\) be the graph on \(W_i\) consisting of the edges whose colours belong to \(Z_i\). Set
\[
G_i=J(v_i)[W_i]-(E\cup P_{i-1}\cup C_i).
\]

Suppose that there is a perfect matching \(M_i\) in \(G_i\) that uses each colour fewer than \(t\) times. For every \(ab\in M_i\), delete the old triangle \(abz\) if it belongs to \(Q_{i-1}\), and then add \(v_iab\) and mark it protected. Let $\ell_i(z)=\ell_{i-1}(z)+\bigl|\{ab\in M_i:abz\in Q_{i-1}\}\bigr|$, and set
\[
Q_i=Q_{i-1}-\{abz\in Q_{i-1}:ab\in M_i\},\ \ \
P_i=P_{i-1}\cup\bigcup_{ab\in M_i}K_{\{v_i,a,b\}},
\]
and
\[
R_i=\bigg(R_{i-1}-\Big(\bigcup_{ab\in M_i}K_{\{v_i,a,b\}}\Big)\bigg)\cup\bigcup_{\substack{ab\in M_i\\abz\in Q_{i-1}}}\{az,bz\}.
\]

The existence, for each $i$, of a matching in which each colour is used fewer than $t$ times is necessary for the above procedure to succeed.
Next, we show that there is such a matching $M_i$ in $G_i$ for each $1\leq i\leq b$. Fix $1\leq i\leq b$.
Since \(N\) is odd and \(E\) has even degrees, \(K_N-E\) has even degrees. Removing or adding the edges of a triangle preserves degree parity. Hence every \(R_i\) has even degrees, so \(|W_i|\) is even.
Since all old triangles avoid \(D\), $d_{R_0}(v)=N-1-d_E(v)$ for every $v\in D$.
Each earlier round adds at most one triangle containing \(v_i\), because the matching chosen in that round uses \(v_i\) at most once. Therefore
\begin{equation}\label{eq:clean-W}
|W_i|\ge N-1-d_E(v_i)-2(i-1)\ge N-1-r-2b.
\end{equation}
Claim that \(v_j\not\in W_i\) for $j<i$. Indeed, if \(v_iv_j\in E\), then $v_iv_j\not\in R_{i-1}$. For \(v_iv_j\not\in E\), round \(j\) covers every edge still uncovered at \(v_j\). Since subsequent deletions affect only old triangles, all of which avoid \(D\), no edge incident with \(v_j\) becomes uncovered again. Thus \(d_{R_{i-1}}(v_j)=0\) for every \(j<i\), and hence \(v_j\notin W_i\).
Consequently, the edges inside \(W_i\) covered by triangles inserted in round \(j\) form a submatching of \(M_j\). It follows that
\[
\Delta(P_{i-1}[W_i])\le i-1\le b.
\]
Since each earlier round deletes at most \(N/2\) old triangles, $\lambda|Z_i|\le\sum_z\ell_{i-1}(z)\le(i-1)N/2\le bN/2,$
and so $|Z_i|\le\lambda/2$. Since each colour class is a matching, $$\Delta(C_i)\le |Z_i|\le\lambda/2.$$

Recall that $W_i=N_{R_{i-1}}(v_i)$. Since \(v_ia\not\in E\) for every \(a\in W_i\), $J(v_i)[W_i]=H(v_i)[W_i]\setminus E$. Then
\[
\begin{aligned}
\delta(G_i)
&\ge 0.7499N-(N-|W_i|)-r-b-\lambda/2\\
&\ge 0.7499N-1-2r-3b-\lambda/2\\
&\ge 0.7497N-1-3b-\lambda/2\\
&\ge\left(0.7497-6\sqrt\eta-\sqrt2\eta^{1/4}/2\right)N-1,
\end{aligned}
\]
where the second inequality holds by \eqref{eq:clean-W}, and the last inequality holds by $b\le2\sqrt\eta\,N$ and $\lambda=\sqrt{bN}\le\sqrt2\,\eta^{1/4}N$.
For sufficiently small \(\eta\) and sufficiently large \(N\), we therefore have
\[
\delta(G_i)>\frac35N\ge\frac35|W_i|.
\]
It follows from \eqref{eq:clean-W} that $N/2\le |W_i|\le N$.
As \(|W_i|\) is even, Lemma \ref{lem:matching} (2) supplies a perfect matching \(M_i\) in \(G_i\) using each colour fewer than \(t\) times. 

It remains to bound the maximum degree of the final leave.
For each vertex \(z\), if \(\ell_{i-1}(z)\ge\lambda\), then $\ell_i(z)=\ell_{i-1}(z).$
If \(\ell_{i-1}(z)<\lambda\), then the matching \(M_i\) uses colour \(z\) fewer than \(t\) times, and so $\ell_i(z)<\lambda+t.$
To sum up, for all $i$ and $z$, $$\ell_i(z)\le\lambda+t.$$
For every \(x\notin D\), the preliminary deletions remove at most \(b\) triangles containing \(x\). Indeed, each such triangle contains a vertex \(v\in D\), and each edge \(xv\) belongs to at most one triangle of \(\mathcal T\). Therefore
\[
d_{R_0}(x)\le d_L(x)+2b\le q+2b.
\]
Replacing an old triangle \(abz\) by \(v_iab\) changes the leave by
\[
+az+bz-v_ia-v_ib.
\]
Thus the leave degrees of \(a\) and \(b\) remain unchanged, the leave degree of \(z\) increases by two, and that of \(v_i\) decreases by two. If \(ab\in M_i\) was not covered by an old triangle, adding \(v_iab\) only decreases leave degrees. Thus for \(x\notin D\),
\[
d_{R_b}(x)\le q+2b+2\ell_b(x)
\le q+2b+2(\lambda+t).
\]
All vertices in \(D\) have leave degree zero after the last round. Consequently,
\[
\begin{aligned}
\Delta(R_b)
&\le q+2b+2\sqrt{bN}+2t
&\le
\left(5\sqrt\eta+2\sqrt2\,\eta^{1/4}\right)N
+2\lceil20\log N\rceil.
\end{aligned}
\]
Choose \(\eta\) sufficiently small that $5\sqrt\eta+2\sqrt2\,\eta^{1/4}\le\rho/2$, and \(N\) sufficiently large that $2\lceil20\log N\rceil\le\rho N/2.$ It follows that
\[
\Delta(R_b)\le\rho N.
\]
Let $Q=Q_b\dcup \{v_iab:ab\in M_i\text{ and }1\leq i\leq b\}$. Then $Q\subseteq H$ is a $K_3$-packing of $K_N-E$ with leave $L_0=R_b$. The leave $L_0$ has even degrees and satisfies $\Delta(L_0)\le\rho N.$
\end{proof}

\section{Cover down lemma}\label{sec:cover}

The following Lemma \ref{lem:cover} (Cover down lemma) serves as the engine of the iterative absorption method.
Fix
\begin{equation}\label{eq:constants}
\eps=10^{-5},\  \ p=\frac{\eps^3}{10^6},\ \ \mu=\frac{6p}{\eps},\ \ \rho=\frac{p^2\eps}{100}\ \text{ and }\ \gamma=0.7499
\end{equation}
throughout this section. These choices are used only to simplify numerical estimates.

\begin{lemma}\label{lem:cover}
There is an absolute \(M_0\) with the following property. Let $N,m$ be odd integers with $ m\ge M_0$ and $\eps N/2\le m\le\eps N$.
Let \(U\subseteq V\) with \(N=|V|\) and \(m=|U|\), \(Z\subseteq U\) with \(|Z|\le\eps m\), and suppose a \(3\)-uniform hypergraph \(J\) on \(V\) satisfies
\[
 \delta_2(J)\ge\gamma N\ \text{ and }\
 |N_J(ab)\cap U|\ge\gamma m\ \text{ for any }ab\in\binom V2.
\]
If \(F\) is an even-degree graph on \(V\), with \(\Delta(F)\le\mu N\) and \(F[U]=\varnothing\), then \(J\) has a $K_3$-packing of \(K_V-F\) whose leave is \(K_U-F'\), where \(F'\) has even degrees,
\[
 \Delta(F')\le\mu m\ \text{ and }\ F'[Z]=\varnothing.
\]
Moreover, if \(K_V-F\) is triangle-divisible, so is the leave.
\end{lemma}
\begin{proof}
Write \(W=V\setminus U\). We choose \(M_0\) sufficiently large to satisfy all the requirements below. Since the displayed parameters are absolute constants and $\frac{\varepsilon N}{2}\le m\le\varepsilon N$, this choice is independent of the input. We first reserve a sparse even-degree bipartite graph between $W$ and $U$, then cover the pairs inside $W$, and finally cover the remaining cross pairs by compatible matchings.

\begin{claim}\label{claim:R_property}
There is a bipartite graph $R\subseteq K_{W,U}-F$ with all degrees even such that the following holds:
\begin{itemize}
    \item[(1)] $0.99pm\le d_R(v)\le1.01pm$ for \(v\in W\),
    \item[(2)] $d_R(a)\le2pN$ for \(a\in U\),
    \item[(3)] $|N_R(v)\cap N_R(w)|\le2p^2m$ for \(v,w\in W,\ v\ne w\),
    \item[(4)] $|N_R(v)\cap N_J(va)|\ge0.7pm$ for \(v\in W,\ a\in U\)
    \item[(5)] $|N_R(v)\cap N_R(w)\cap N_J(vw)|\ge0.5p^2m$ for \(v,w\in W,\ v\ne w\),
    \item[(6)] $|N_R(v)\cap Z|\le3p\varepsilon m$ for \(v\in W\).
\end{itemize}
\end{claim}
\begin{proof}
Choose each edge of \(K_{W,U}-F\) independently with probability \(p\), obtaining \(R_0\). Recall that \[
\mu N\le\frac{2\mu}{\varepsilon}m\ \text{ and }\
\frac{2\mu}{\varepsilon}=1.2\cdot10^{-10}.
\]
Since $|U|-\Delta(F)\leq d_{K_{W,U}-F}(v)\leq |U|$ for each \(v\in W\), $\big(1-\frac{2\mu}{\varepsilon}\big)pm \le\mathbb Ed_{R_0}(v)\le pm$. Then by Lemma \ref{lem:concentration} (ii) and the union bound, with probability at least $\frac{6}{7}$, $0.995pm\le|R_0(v)|\le1.005pm$.

Since $d_{K_{W,U}-F}(a)\leq |W|\leq N$ for any $a\in U$, $\mathbb Ed_{R_0}(a)\leq pN$. Therefore by Lemma \ref{lem:concentration} (ii) and the union bound, with probability at least $\frac{6}{7}$, $d_{R_0}(a)\le1.5pN$.

Since $d_{K_{W,U}-F}(z)\leq |U|$ for any $z\in W$, $\mathbb E|N_{R_0}(v)\cap N_{R_0}(w)|\leq p^2m$ for \(v,w\in W,\ v\ne w\). Therefore by Lemma \ref{lem:concentration} (ii) and the union bound, with probability at least $\frac{6}{7}$, $|N_{R_0}(v)\cap N_{R_0}(w)|\le1.5p^2m$.

Since $|N_J(va)\cap U|\geq \gamma m$ for $v\in W,a\in U$ and $\Delta(F)\leq \mu N$, $|N_{K_{W,U}-F}(v)\cap N_J(va)\cap U|\geq \big(\gamma-\frac{2\mu}{\varepsilon}\big)m$, and so $\mathbb E|N_{R_0}(v)\cap N_J(va)|\ge\big(\gamma-\frac{2\mu}{\varepsilon}\big)pm$.
Then by Lemma \ref{lem:concentration} (ii) and the union bound, with probability at least $\frac{6}{7}$, $|N_{R_0}(v)\cap N_J(va)|\ge0.72pm$.

Similarly, since $|N_J(vw)\cap U|\geq \gamma m$ for $v,w\in W$ with $v\not=w$ and $\Delta(F)\leq \mu N$, $|N_{K_{W,U}-F}(v)\cap N_{K_{W,U}-F}(w)\cap N_J(vw)\cap U|\geq \big(\gamma-\frac{4\mu}{\varepsilon}\big)m$, and so $\mathbb E|N_{R_0}(v)\cap N_{R_0}(w)\cap N_J(vw)|\ge\big(\gamma-\frac{4\mu}{\varepsilon}\big)p^2m$.
Then by Lemma \ref{lem:concentration} (ii) and the union bound, with probability at least $\frac{6}{7}$, $|N_{R_0}(v)\cap N_{R_0}(w)\cap N_J(vw)|\ge0.6p^2m$.

Since $|N_{K_{W,U}-F}(v) \cap Z|\leq |Z|\leq \varepsilon m$ for \(v\in W\), $\mathbb E|N_{R_0}(v)\cap Z|\leq p\varepsilon m$, and so with probability at least $\frac{6}{7}$, $|N_{R_0}(v)\cap Z|\le2p\varepsilon m$ by Lemma \ref{lem:concentration} (ii) and the union bound.

To sum up, there is a choice of \(R_0\) satisfying
\begin{equation}\label{eq:r_0_prop}
\begin{aligned}
0.995pm\le d_{R_0}(v)\le1&.005pm,\ \ d_{R_0}(a)\le1.5pN, \\
|N_{R_0}(v)\cap N_{R_0}(w)|\le1.5p^2m&,\ \ |N_{R_0}(v)\cap N_J(va)|\ge0.72pm, \\
|N_{R_0}(v)\cap N_{R_0}(w)\cap N_J(vw)|\ge0&.6p^2m,\  \text{ and}\ \ |N_{R_0}(v)\cap Z|\le2p\varepsilon m.
\end{aligned}
\end{equation}

We next correct the degree parities by toggling edges of \(K_{W,U}-F\). Start with \(R=R_0\). Whenever an edge \(e\) is toggled, replace the current graph \(R\) by \(R\triangle\{e\}\). Note that an edge may be toggled more than once in the following.
Pair the odd-degree vertices of \(W\), leaving at most one unpaired. Claim that for each pair, there is a common neighbour in \(K_{W,U}-F\) that has been chosen at most
\[
c-1=\lceil4N/m\rceil-1
\]
times. Indeed, the number of common neighbours in \(K_{W,U}-F\) is at least $m-2\mu N>0.99m$, and at most \((N/2)/c\le m/8\) vertices have already been chosen \(c\) times. Since $0.99m>m/8$, the desired common neighbour exists. Toggle the two corresponding edges for every pair. These operations correct the parity of pairs in $W$ without changing the parity of any $u\in U$.

Now pair the odd-degree vertices of \(U\), again leaving at most one unpaired. For each pair, choose a common neighbour in \(W\), using distinct vertices of \(W\) for different pairs, and toggle the corresponding two edges. This is possible because each pair has at least \(|W|-2\mu N\) common neighbours in \(K_{W,U}-F\), whereas at most \(m/2\) choices are occupied. These operations preserve the parity of all vertices in $W$.

The numbers of odd-degree vertices in the two parts of a bipartite graph have the same parity. Hence either every degree is now even, or exactly one odd-degree vertex remains in each part, say \(v\in W\) and \(a\in U\). If \(va\notin F\), toggle \(va\). For $va\in F$, claim that there is a path \(v a' v' a\) in \(K_{W,U}-F\), with \(a'\ne a\) and \(v'\ne v\). Indeed, there are at least \(m-\mu N-1>0\) choices for \(a'\), and then at least \(|W|-2\mu N-1>0\) choices for \(v'\). For such a path \(v a' v' a\), toggle its three edges.

$R$ is obtained from $R_0$ by toggling the edges as described above.
Altogether, at most five edges for each $w\in W$ and at most \(2c+3=O(1/\varepsilon)\) edges for each $u\in U$ have been toggled. Note that
\begin{equation}
\begin{aligned}
d_{R_0}(v)-5\le d_{R}(v)\le d_{R_0}(v)+5&,\ \ d_{R}(a)\le d_{R_0}(a)+2c+3, \\
|N_{R}(v)\cap N_{R}(w)|\le|N_{R_0}(v)\cap N_{R_0}(w)|+10,&\ \ |N_{R}(v)\cap N_J(va)|\ge|N_{R_0}(v)\cap N_J(va)|-5, \\
|N_{R}(v)\cap N_{R}(w)\cap N_J(vw)|\ge|N_{R_0}(&v)\cap N_{R_0}(w)\cap N_J(vw)|-10,\text{ and}\\
|N_{R}(v)\cap Z|\le|N_{R_0}&(v)\cap Z|+5.\notag
\end{aligned}
\end{equation}
For sufficiently large \(M_0\), it follows from \eqref{eq:r_0_prop} that the resulting graph \(R\) has all degrees even and satisfies (1)--(6).
\end{proof}
Set
\[
E=F\mathbin{\dot\cup}K_U\mathbin{\dot\cup}R.
\]
Note that $E$ has all degrees even since \(m\) is odd, and $\Delta(E)\le(\mu+\varepsilon+2p)N<10^{-4}N$.
By Lemma \ref{lem:clean}, \(J\) has a $K_3$-packing of \(K_V-E\) whose leave \(L_0\) has all degrees even and satisfies
\[
\Delta(L_0)\le\rho N.
\]
Therefore the uncovered graph in \(K_V-F\) is $K_U\mathbin{\dot\cup}R\mathbin{\dot\cup}L_0$, and $L_0[U]=\varnothing$.

We cover the edges of \(L_0[W]\) greedily. For each \(vw\in L_0[W]\), choose $a\in N_R(v)\cap N_R(w)\cap N_J(vw)$ such that \(va\) and \(wa\) are unused, and insert the triple \(vwa\). At either endpoint, at most \(\rho N\) reservoir edges have previously been used. Since $\rho N\le p^2m/50$ and $|N_R(v)\cap N_R(w)\cap N_J(vw)|\ge0.5p^2m$ for \(v,w\in W\) with \( v\ne w\),
the number of available choices is at least $0.5p^2m-2\rho N \ge0.46p^2m>0$.
Consequently, this procedure covers every edge of \(L_0[W]\) without using any edge inside \(U\).

For each \(v\in W\), let \(S_v\subseteq U\) be its remaining uncovered cross-neighbour. Note that $|S_v\triangle N_R(v)|=d_{L_0}(v)\le\rho N\le p^2m/50$ and $|S_v| =d_R(v)+d_{L_0}(v)-2d_{L_0[W]}(v)$. In particular, \(|S_v|\) is even. Claim that
\begin{equation}\label{eq:S_v_prop}
\begin{aligned}
0.98pm\le|S_v|&\le1.02pm
&& (v\in W),\\
|S_v\cap S_w|&\le3p^2m
&& (v,w\in W,\ v\ne w),\\
|\{v\in W:a\in S_v\}|&\le3pN
&& (a\in U),\\
|S_v\cap N_J(va)|&\ge0.69pm
&& (v\in W,\ a\in U),\\
|S_v\cap Z|&\le4p\varepsilon m
&& (v\in W).
\end{aligned}
\end{equation}
Indeed, for the third inequality, $|\{v\in W:a\in S_v\}|\le d_R(a)+d_{L_0}(a)\le2pN+\rho N\le3pN$ by Claim \ref{claim:R_property} (2).
It follows from Claim \ref{claim:R_property} and $|S_v\triangle N_R(v)|\le p^2m/50$ that the other inequalities hold.

Let $G_v=J(v)[S_v]-K_Z$ for every $v\in W$ and $T=\lceil p^{3/2}N\rceil$. It remains to find pairwise edge-disjoint perfect matchings $M_v\subseteq G_v$ for each $v\in W$.
Enumerate \(W=\{v_1,\ldots,v_q\}\) and choose the matchings successively. Suppose \(M_{v_1},\ldots,M_{v_{i-1}}\) have been selected, and write
\[
D_{i-1}=\bigcup_{j<i}M_{v_j}.
\]
If
\begin{equation}\label{eq:maxdegree_D_i-1}
\begin{aligned}
\Delta(D_{i-1}[S_{v_i}])\le T,
\end{aligned}
\end{equation}
choose \(T\) pairwise edge-disjoint perfect matchings $A_{i,1},\ldots,A_{i,T}$ in \(G_{v_i}-D_{i-1}\). These can be found successively. Indeed, for any $a\in S_{v_i}$, $d_{G_{v_i}}(a)\geq|S_{v_i}\cap N_J(v_ia)|-|S_{v_i}\cap Z|\ge(0.69-4\varepsilon)pm\ge0.68pm$ by \eqref{eq:S_v_prop}. Then $\delta(G_{v_i})\ge0.68pm$. Note that $\frac{T}{pm}\le\frac{2\sqrt p}{\varepsilon}+\frac1{pm}<0.01$. When selecting the \(j\)-th matching, $G_{v_i}-D_{i-1}-\bigcup_{h<j} A_{i,h}$ has minimum degree at least
\[
0.68pm-T-(j-1)
\ge0.68pm-2T
\ge0.66pm
>\frac{|S_{v_i}|}{2}.
\]
Since \(|S_{v_i}|\) is even, Dirac's theorem guarantees a perfect matching of $G_{v_i}-D_{i-1}-\bigcup_{h<j} A_{i,h}$. Choose \(M_{v_i}\) uniformly from $A_{i,1},\ldots,A_{i,T}$. If \eqref{eq:maxdegree_D_i-1} fails, set \(M_{v_i}=\varnothing\) and continue.

Next we show that \eqref{eq:maxdegree_D_i-1} holds with positive probability at every step. Fix \(i\) and \(a\in S_{v_i}\), and let
\[
I_{i,a}=\{j<i:a\in S_{v_j}\}.
\]
For \(j\in I_{i,a}\), let \(X_j\) indicate that \(M_{v_j}\) contains an edge joining \(a\) to a vertex of \(S_{v_i}\). The selected nonempty matchings are pairwise edge-disjoint, so
\begin{equation}\label{eq:degree_D_i-1(a)}
\begin{aligned}
d_{D_{i-1}[S_{v_i}]}(a)
=\sum_{j\in I_{i,a}}X_j.
\end{aligned}
\end{equation}
If \(I_{i,a}=\varnothing\), then \(d_{D_{i-1}[S_{v_i}]}(a)=0\), and so the desired bound holds trivially. Hence assume \(|I_{i,a}|\ge1\).
Condition on the entire history before step \(j\). If step $j$ selects a nonempty matching, then its candidate matchings are pairwise edge-disjoint. Thus each edge from \(a\) to \(S_{v_i}\cap S_{v_j}\) belongs to at most one candidate matching, giving
\[
\Pr(X_j=1\mid\text{history})
\le\frac{|S_{v_i}\cap S_{v_j}|}{T}
\le\frac{3p^2m}{T}.
\]
The same bound holds if the step selects the empty matching.

Let $\theta=\frac{3p^2m}{T}$ and $B\sim\operatorname{Bin}(|I_{i,a}|,\theta)$. By \eqref{eq:S_v_prop}, $|I_{i,a}|\le3pN$, and so
\[
\mathbb EB
\le\frac{9p^3Nm}{T}
\le9p^{3/2}m
\le9\varepsilon T
<\frac T2.
\]
Applying Lemma \ref{lem:concentration} (i) and Lemma \ref{lem:sum_random},
$$
\Pr(d_{D_{i-1}[S_{v_i}]}(a)\ge T)\le\Pr(B\ge T)\le\Pr(B-\mathbb EB>T/2)\le2\exp\left(-\frac{T^2}{2|I_{i,a}|}\right)\le2\exp\left(-\frac{p^2N}{6}\right),
$$
where the last inequality uses \(|I_{i,a}|\le3pN\) and \(T\ge p^{3/2}N\).

There are at most \(N^2\) choices of \((i,a)\), and $2N^2e^{-p^2N/6}<1$ for sufficiently large \(M_0\). A union bound therefore gives an outcome in which \eqref{eq:maxdegree_D_i-1} holds at every step. In this outcome every \(M_v\) is a perfect matching, and these matchings are pairwise edge-disjoint.

For each \(v\in W\) and each \(ab\in M_v\), insert the triple \(vab\). These triples belong to \(J\) and cover exactly the remaining cross edges. Their edges inside \(U\) are pairwise distinct and avoid \(K_Z\). Consequently, the final leave is \(K_U-F'\), where
\[
F'=\bigcup_{v\in W}M_v.
\]
By \eqref{eq:S_v_prop}, for every \(a\in U\),
\[
d_{F'}(a)
=|\{v\in W:a\in S_v\}|
\le3pN
\le\frac{6p}{\varepsilon}m
=\mu m,
\]
and \(F'[Z]=\varnothing\).

Finally, \(K_V-F\) has all degrees even because \(N\) is odd and \(F\) has all degrees even. Removing triangles preserves degree parities, so the leave \(K_U-F'\) also has all degrees even. Since \(m\) is odd, \(F'\) has all degrees even. Removing triangles also preserves the edge count modulo three. Hence, if \(K_V-F\) is triangle-divisible, then so is the leave.
\end{proof}

\section{Proof of Theorem~\ref{thm:main} and Proposition \ref{prop:construct-2}}

\begin{proof}[Proof of Theorem~\ref{thm:main}]
Let $\eps=10^{-5}$, \(\beta=3\varepsilon/4\), $\gamma_0=0.74995$, $\mu=6\times10^{-16}$ and $\gamma=0.7499$. Choose \(M\) sufficiently large for Lemmas \ref{lem:nested} and \ref{lem:cover}.
Let $m_* =\lceil\frac{M+6}{\beta}\rceil$,
\(C=C(m_*)\) be given by Theorem~\ref{thm:universal}, and choose \(t\) satisfying \eqref{eq:t-choice} with \(R_0=2C+5\).
Choose $n>\max\{t,20000,C/\mu\}$ sufficiently large for Theorem~\ref{thm:universal} and Lemma \ref{lem:nested}.

By Lemma~\ref{lem:nested}, there is a ($\gamma_0,\eps, M$)-vortex $V(H)=U_0\supset U_1\supset\cdots\supset U_r$ in $H$. Let \(j\) be the first index with \(|U_j|\le t\).
It follows from Theorem~\ref{thm:universal} with \(U=U_r\) and \(B=U_j\) that $H$ has a $K_3$-absorber $A$ for all triangle-divisible graphs on \(U_r\), with \(e(A)\le C\) and \(A[U_j]=\varnothing\).
Apply Lemma~\ref{lem:adjust} to produce the modified nested sets $V(H)=U_0'\supset U_1'\supset\cdots\supset U_r'$ satisfying \eqref{eq:adjust-avoid}--\eqref{eq:adjust-neighbours}. Their terminal set is \(U_r'=U_r\), and \(A[U_1']=\varnothing\).

Since $H$ has a \(K_3\)-decomposition of \(A\), \(A\) is $K_3$-divisible. By $n\equiv 1\text{ or }3\pmod{6}$, \(K_n\) is $K_3$-divisible, and so \(K_n-A\) is $K_3$-divisible. Note that \(\delta_2(H)\ge0.75n-2\ge0.7499n\) and \(\Delta(A)\le e(A)\le C\le\mu n\) by the choices of $n$. Start with \(F_0=A\). For \(i=0,\ldots,r-1\), apply
Lemma~\ref{lem:cover} with
\[
 V=U_i',\quad U=U_{i+1}',\quad J=H[U_i'] \ \ \text{ and }\ \
 Z=\begin{cases}U_{i+2}'&i+2\le r,\\\varnothing&i=r-1.\end{cases}
\]
At the start of each round the current leave is \(K_{U_i'}-F_i\), where
\[
 \Delta(F_i)\le\mu|U_i'|,\ \ F_i[U_{i+1}']=\varnothing \ \text{ and }\ K_{U_i'}-F_i\text{ is } K_3\text{-divisible}.
\]
Lemma~\ref{lem:cover} preserves them for the next round, by protecting \(U_{i+2}'\). Its host and size assumptions follow from Lemma~\ref{lem:adjust}.
The deeper protected set has size at most \(\eps|U_{i+1}'|\).

All the chosen triangles are edge-disjoint, since each round uses only the current leave. Note that all chosen triangles correspond to hyperedges in $H$. At the end they decompose \(K_n-A-L\) for a triangle-divisible graph \(L\subseteq K_{U_r}\). By the property of \(A\), \(H\) has a $K_3$-decomposition of \(A\dcup L\). Together the two decompositions partition every pair of \(V(H)\) exactly once into hyperedges of \(H\), giving the required
Steiner triple system.
\end{proof}

We conclude this section with the proof of Proposition \ref{prop:construct-2}. The construction below is adapted from Lee's construction in \cite{Lee}.
\begin{proof}[Proof of Proposition \ref{prop:construct-2}]
Let $V$ be a set of $n$ elements and let $$V=V_0\sqcup V_1\sqcup V_2\sqcup V_3$$ be a partition, where \(a_i=|V_i|\) for every $0\leq i\leq 3$. Define a \(3\)-uniform hypergraph \(H\) (see Figure \ref{fig:hypergraph_H}) on \(V\) by
\[
H=E_0\cup E_1\cup E_2\cup E_3,
\]
where $E_0=\{e\in \tbinom V3: |e\cap V_0|=2\}$, $E_1=\{e\in \tbinom V3:e\text{ meets }V_0,V_i,V_j\text{ for some }1\le i<j\le3\}$, $E_2=\bigcup_{i=1}^3 \binom{V_i}{3}$, and $E_3=\{e\in\tbinom V3: |e\cap V_i|=2,\ |e\cap V_j|=1\text{ for some distinct }i,j\in\{1,2,3\}\}$.
\begin{figure}
  \centering
  \includegraphics[width=16.5cm]{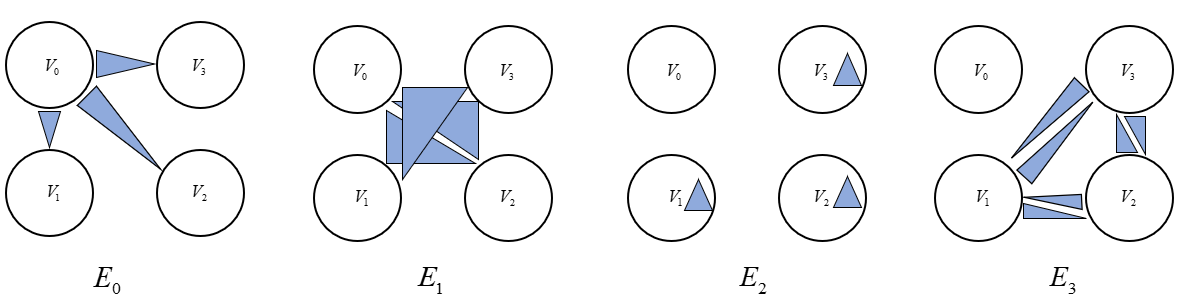}\\
  \caption{Vertex subsets and hyperedge subsets of $H$.}\label{fig:hypergraph_H}
\end{figure}

Let $n=4q+r$, where $r\in\{1,3\}$.
Choose the part sizes $(a_0,a_1,a_2,a_3)$ as follows:
\[
\begin{array}{c|c|c}
r & \text{parity of }q &(a_0,a_1,a_2,a_3)\\ \hline
1 & \text{even} &(q-2,q+1,q+1,q+1)\\
1 & \text{odd} &(q+1,q,q,q)\\
3 & \text{even and odd} &(q,q+1,q+1,q+1).
\end{array}
\]
Note that $a_0+a_1+a_2+a_3=n$ and $\max_i a_i=q+1$.
Let \(x,y\) be a pair of vertices. A direct inspection gives
\[d_H(xy)=
\begin{cases}
n-a_0, &x,y\in V_0,\\
n-a_i-1, &x\in V_0,\ y\in V_i,\\
n-a_0-2, &x,y\in V_i,\\
n-a_k-2, &x\in V_i,\ y\in V_j\ \text{ and }\ \{i,j,k\}=\{1,2,3\}.
\end{cases}
\]
Consequently, $\delta_2(H)\ge n-\max_i a_i-2=n-q-3$.
Since \(n=4q+r\) with \(r\in\{1,3\}\), $n-q-3-\left(3n/4-3\right)=n/4-q=r/4>0.$
Hence
\[
\delta_2(H)\ge \frac34n-3.
\]

It remains to prove that \(H\) contains no Steiner triple system. Suppose, for a contradiction, that \(S\subseteq H\) is a Steiner triple system on \(V(H)\). Let $$b=|S\cap E_1|\ \text{ and }\ c=|S\cap E_3|.$$
Since $|e\cap V_0|\leq 2$ for each $e\in H$, every pair inside \(V_0\) must be covered by a hyperedge in $E_0$. Each such hyperedge contains exactly one pair from \(V_0\). Therefore
$|S\cap E_0|=\binom{a_0}{2}.$ 
Now count the pairs with one endpoint in \(V_0\) and the other in \(V\setminus V_0\). There are $a_0(n-a_0)$ such pairs in total. The hyperedges in $S\cap E_0$ cover $2\binom{a_0}{2}=a_0(a_0-1)$ of them. Hence the number of remaining pairs is
\[
a_0(n-a_0)-a_0(a_0-1)
=a_0(n-2a_0+1).
\]
Only hyperedges of $ E_1$ can cover these remaining pairs, and each hyperedge in $ E_1$ covers exactly two of them. Then
\begin{equation}\label{eq:2b}
2b=a_0(n-2a_0+1).
\end{equation}

Next consider the pairs joining two distinct parts among \(V_1,V_2,V_3\). Their total number is
\[
P=a_1a_2+a_1a_3+a_2a_3.
\]
A hyperedge of $ E_1$ covers exactly one such pair, and a hyperedge of $E_3$ covers exactly two. 
Since there is no hyperedge $e\in E(H)$ such that $|e\cap V_i|=1$ for every $i\in\{1,2,3\}$,
\begin{equation}\label{eq:P=b+2c}
P=b+2c.
\end{equation}

For $r=1$, or $r=3$ and $q$ even, \(a_0\) is even and \(a_1,a_2,a_3\) are all odd. Then $P=a_1a_2+a_1a_3+a_2a_3$ is odd. Let \(a_0=2t\), and so $b=t(n-4t+1)$ by \eqref{eq:2b}. Since \(n\) is odd, \(n-4t+1\) is even, and hence \(b\) is even. Thus $P=b+2c$ is even, a contradiction.
For \(r=3\) and \(q\) odd, \(a_0=q\) is odd and \(a_1=a_2=a_3=q+1\) is even.
Write \(a_0=2t+1\). Since \(n\equiv3\pmod4\),
\[
b=(2t+1)\frac{n-2(2t+1)+1}{2}=(2t+1)\left(\frac{n-1}{2}-2t\right)
\]
is odd. By \eqref{eq:P=b+2c}, $P$ is odd. Meanwhile \(P\) is even because all \(a_1,a_2,a_3\) are even, a contradiction.
Therefore \(H\) contains no Steiner triple system.
\end{proof}

\section{Concluding remarks}
In this paper, we investigate the existence of Steiner triple systems in dense 3-uniform hypergraphs and construct a 3-uniform hypergraph with high minimum codegree that contains no STS($n$). We determine exact minimum codegree thresholds for Steiner triple systems in 3-uniform hypergraphs, and give a resolution of Conjecture \ref{conj:lee_conj_STS} posed by Lee \cite{Lee}.

The problem of minimum $l$-degree conditions guaranteeing perfect matchings in hypergraphs has attracted considerable attention (cf. \cite{HLWY,HPS}). Since a Steiner triple system is a two-dimensional generalization of a perfect matching, a further research topic is to examine the minimum degree conditions guaranteeing a Steiner triple system in hypergraphs.

A Steiner system S($t,t+1,n$) is a collection of $(t+1)$-element subsets of $n$ vertices such that every $t$-element subset is contained in exactly one $(t+1)$-element subset. For the existence of S($t,t+1,n$)s, the interested reader is referred to \cite{DP24,GKLO,Hanani,Keevash14}. An S($t,t+1,n$) is a $t$-dimensional generalization of a perfect matching. An interesting task is to determine exact minimum codegree thresholds for S($t,t+1,n$)s in $(t+1)$-uniform hypergraphs.

\section*{Acknowledgements}

\section*{Declaration on the use of generative AI}

During the preparation of this manuscript, the authors used generative artificial intelligence. The principal ideas and proof outline had already been developed by the authors before the tool was used. The tool assisted with the proof of Lemma \ref{lem:pivot}. The authors reviewed and edited all AI-assisted material, verified the mathematical arguments, and take full responsibility for the content of the manuscript.

\end{document}